\documentclass[11pt]{article}
\usepackage[margin=1in]{geometry}
\usepackage{microtype}
\usepackage{amsmath,amssymb,amsthm,mathtools,booktabs}
\usepackage{tikz}
\usepackage{pgfplots}
\pgfplotsset{compat=1.18}
\usetikzlibrary{positioning,arrows.meta,calc,decorations.pathreplacing}
\usepackage[font=small,labelfont=bf,skip=5pt]{caption}
\usepackage{enumitem}
\setlist{topsep=3pt,itemsep=1pt,parsep=0pt,partopsep=0pt}
\usepackage[colorlinks=true,linkcolor=blue,citecolor=blue,urlcolor=blue]{hyperref}
\definecolor{cbl}{RGB}{24,92,178}
\definecolor{crd}{RGB}{196,42,42}
\definecolor{cgr}{RGB}{15,132,118}
\tikzset{vw/.style={circle,draw,fill=white,inner sep=0pt,minimum size=4.8pt,line width=0.6pt},
  vb/.style={vw,fill=black},vd/.style={vw,draw=black!35},
  hv/.style={circle,draw,fill=white,inner sep=0pt,minimum size=7pt,line width=0.8pt},
  lab/.style={font=\scriptsize,inner sep=1.5pt},sub/.style={font=\small},
  arr/.style={-{Stealth[length=4.2pt]},line width=0.7pt,draw=cbl,shorten >=1.5pt,shorten <=1.5pt}}

\newtheorem{theorem}{Theorem}[section]
\newtheorem{lemma}[theorem]{Lemma}
\newtheorem{proposition}[theorem]{Proposition}
\newtheorem{corollary}[theorem]{Corollary}
\newtheorem{conjecture}[theorem]{Conjecture}
\theoremstyle{definition}
\newtheorem{definition}[theorem]{Definition}
\newtheorem{example}[theorem]{Example}
\newtheorem{problem}[theorem]{Problem}
\theoremstyle{remark}
\newtheorem{remark}[theorem]{Remark}

\newcommand{\ch}{\operatorname{ch}}
\newcommand{\cov}{\operatorname{cov}}
\newcommand{\F}{\mathcal F}
\newcommand{\cH}{\mathcal H}
\newcommand{\C}{\mathcal C}
\newcommand{\K}{\mathcal K}
\newcommand{\cA}{\mathcal A}
\newcommand{\cB}{\mathcal B}
\newcommand{\cE}{\mathcal E}
\newcommand{\stirling}[2]{\genfrac{\{}{\}}{0pt}{}{#1}{#2}}

\title{Beyond the First Two Choice-Number Thresholds\\ of Complete Bipartite Graphs}
\author{Julian Allagan$^{1,*}$, Benkam Bobga Jr.$^{2}$, Kevin Pereyra$^{3}$,\\ Fidele F. Ngwane$^{4}$, and Shanzhen Gao$^{5}$\\[6pt]
\small $^{1}$Department of Mathematics, University of Maryland Eastern Shore, Princess Anne, MD 21853, USA\\
\small $^{2}$Department of Mathematics, University of North Georgia, Gainesville, GA, USA\\
\small $^{3}$Departamento de Matem\'atica, Universidad Nacional de San Luis, San Luis 5700, Argentina\\
\small $^{4}$Department of Mathematics and Statistics, University of South Carolina Salkehatchie,\\
\small Walterboro, SC 29488, USA\\
\small $^{5}$Department of Computer Information Systems, Virginia State University, Petersburg, VA 23806, USA\\[4pt]
\small \href{mailto:jallagan@umes.edu}{\texttt{jallagan@umes.edu}},\quad \href{mailto:benkam.bobga@ung.edu}{\texttt{benkam.bobga@ung.edu}},\quad \href{mailto:kdpereyra@unsl.edu.ar}{\texttt{kdpereyra@unsl.edu.ar}},\\
\small \href{mailto:ngwanef@mailbox.sc.edu}{\texttt{ngwanef@mailbox.sc.edu}},\quad \href{mailto:sgao@vsu.edu}{\texttt{sgao@vsu.edu}}\\
\small $^{*}$Corresponding author}
\date{}

\begin{document}
\maketitle

\begin{abstract}
For $\ell\ge1$ and $k\ge0$, let $t_k(\ell)$ be the least $n$ for which
$K_{\ell+k,n}$ is not $\ell$-choosable; the cases $k=0$ and $k=1$ are due to
Erd\H{o}s, Rubin and Taylor and to Hoffman and Johnson. We treat these
thresholds as covering problems on minimal hitting sets. A weighted extension
inequality bounds the covering number from below, with equality for suitable
extensions by isolated lists. Together with incidence enumeration and integer
certificates, this gives $t_2(4)=122$, completing the choice number of
$K_{6,n}$, and $t_2(5)=1451$, and classifies the extremal assignments at
$(k,\ell)=(2,3),(2,4),(3,3),(2,5)$. For fixed $k$, the limit
$\Gamma_k=\lim_{\ell\to\infty}t_k(\ell)/\ell^\ell$ exists and satisfies
$2^{-k}\le\Gamma_k\le(1-e^{-1})^k$. For two $s$-sets adjoined to pairwise
disjoint $s$-sets, the sum of $s^{-|T|}$ over minimal hitting sets $T$ exceeds
$(1-e^{-1})^2$, and this constant is sharp. For $k=2$ and $\ell\ge3$, every
extremal family has a single nontrivial intersection component, and $\Gamma_2$
is characterized by two explicit optimization problems in at most $9$ and $20$
variables. We also expand the canonical covering number through order
$\ell^{\ell-2}$.
\end{abstract}


\section{Introduction}\label{sec:intro}

Let $K_{m,n}$ have parts $M$ and $N$ of sizes $m$ and $n$, respectively,
where $m,n\ge1$.
The choice number $\ch(G)$ of a graph $G$ is the least $r$ for which every
assignment of $r$-element lists admits a proper list coloring. For fixed $m$,
$\ch(K_{m,n})$ is nondecreasing in $n$ and at most $m+1$. Throughout,
$\ell\ge1$ and $k\ge0$ are integers, and $p=1-e^{-1}$. Define
\[
 t_k(\ell):=\min\{n\ge1:\ \ch(K_{\ell+k,n})\ge\ell+1\}.
\]
The minimum exists because $K_{\ell,\ell^\ell}$ is not $\ell$-choosable
\cite{ERT}. In particular,
\begin{equation}\label{eq:steps}
 \ch(K_{m,n})\ge r+1\iff n\ge t_{m-r}(r)\qquad(1\le r\le m),
\end{equation}
so the thresholds determine the choice-number function. Erd\H{o}s, Rubin and
Taylor~\cite{ERT} and Hoffman and Johnson~\cite{HJ} established, respectively,
\[
 t_0(\ell)=\ell^\ell,\qquad t_1(\ell)=\ell^\ell-(\ell-1)^\ell
 \qquad(\ell\ge1).
\]
The extremal assignments for $k=1$ are classified in~\cite{ABSG}.
Beyond these two thresholds, the known exact values are sparse
\cite{HJW,VSN}. We investigate both the finite thresholds and their
asymptotic behavior at fixed $k$.

We develop the covering viewpoint of~\cite{HJ,HJ98,HJW}. For a finite
indexed family $\cA$ of finite lists, a \emph{hitting set} is a subset of
its color set meeting every list. Let $\cH(\cA)$ denote the family of
inclusion-minimal hitting sets. When all lists are nonempty, write
$\tau(\cA)=\min_{T\in\cH(\cA)}|T|$ and define the \emph{deficit} by
\[
 \delta(\cA)=|\cA|-\tau(\cA),
\]
where $|\cA|$ counts indexed lists with multiplicity. For an integer $s\ge1$,
the \emph{weight} is
\[
 W_s(\cA)=\sum_{T\in\cH(\cA)}s^{-|T|}.
\]
An $s$-uniform family consists of lists of size $s$. We also use this
normalization for shortened lists; a family containing an empty list has
weight zero, and the empty family has weight one and deficit zero.
Write $I(\cA)$ for the intersection graph on the list indices, with two
indices adjacent precisely when their lists intersect.

For an $\ell$-uniform family $\F$ on $M$ with $\tau(\F)\ge\ell$, a
\emph{completion} is a family of $\ell$-sets such that every member of
$\cH(\F)$ contains one of them. Its minimum cardinality is denoted by
$\cov_\ell(\F)$. Isomorphism of list assignments allows color relabeling
and permutations within the two parts. Section~\ref{sec:cover} expresses $t_k(\ell)$ as the
minimum of $\cov_\ell(\F)$ over such families of $\ell+k$ lists
(Lemma~\ref{lem:criterion}). Theorem~\ref{thm:weighted} gives
$\cov_\ell(\F)\ge\ell^\ell W_\ell(\F)$, and Theorem~\ref{thm:isoext}
attains this bound by suitable isolated-list extensions.

For $1\le k\le\ell$, the canonical block family $\cB_k$ comprises $\ell$
pairwise disjoint $\ell$-sets $B_1,\dots,B_\ell$ and $k$ pairwise disjoint
transversals $A_1,\dots,A_k$ of these blocks, called the \emph{centers}
\cite{ABSG}. Its minimal hitting sets of size $\ell$ are precisely the block
transversals meeting every center. Inclusion--exclusion gives their number
\begin{equation}\label{eq:N}
 N(\ell,k):=\sum_{j=0}^k(-1)^j\binom kj(\ell-j)^\ell.
\end{equation}
Each must occur in every completion. Larger minimal hitting sets impose
additional constraints: for $k\ge2$, except at $(k,\ell)=(2,2)$, the forced
transversals alone do not constitute a completion (Lemma~\ref{lem:h1} and
Remark~\ref{rem:strict}). For two centers, Theorem~\ref{thm:two} determines
the covering number for every overlap and, in particular,
\[
 U_2(\ell)=N(\ell,2)+\ell(\ell-2)^{\ell-2}\qquad(\ell\ge3)
\]
for disjoint centers. Corollary~\ref{cor:overlap} establishes the optimality
of disjoint centers within this class for $\ell\ge4$. The optimal completions
admit a coordinate-line description; Proposition~\ref{prop:noniso} shows that
the number $J_\ell$ of their isomorphism classes in the disjoint case satisfies
$\log\log J_\ell=\ell\log\ell+O(\log\ell)$.

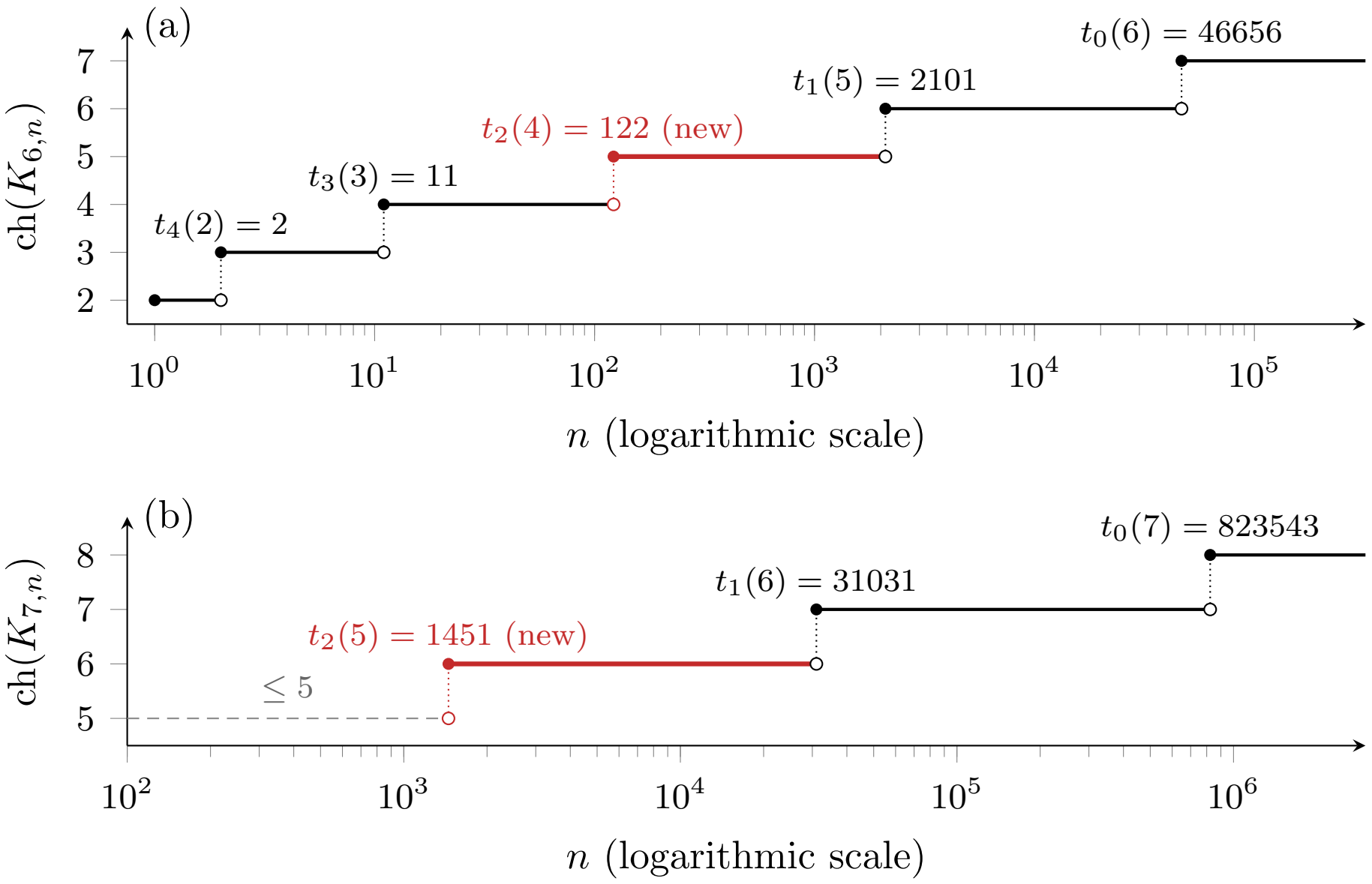
\begin{figure}[ht]
\centering
\pgfplotsset{chstyle/.style={width=12.5cm,axis lines=left,tick align=outside,
  minor tick num=0,label style={font=\small},tick label style={font=\footnotesize},
  clip=false,xlabel={$n$ (logarithmic scale)}}}
\newcommand{\chstep}[4]{%
 \draw[#4] (axis cs:#1,#3) -- (axis cs:#2,#3);
 \fill[#4] (axis cs:#1,#3) circle (1.5pt);}
\newcommand{\chjump}[3]{%
 \draw[densely dotted,draw=#3] (axis cs:#1,#2) -- (axis cs:#1,#2+1);
 \draw[draw=#3,fill=white] (axis cs:#1,#2) circle (1.5pt);}
\newcommand{\chlab}[4]{\node[anchor=south,font=\scriptsize,inner sep=2.5pt,text=#4] at (axis cs:#1,#2) {#3};}
\begin{tikzpicture}
\begin{semilogxaxis}[chstyle,height=4.2cm,xmin=0.75,xmax=320000,ymin=1.5,ymax=7.7,
  ytick={2,3,4,5,6,7},xtick={1,10,100,1000,10000,100000},ylabel={$\ch(K_{6,n})$}]
\chstep{1}{2}{2}{thick}\chjump{2}{2}{black}
\chstep{2}{11}{3}{thick}\chjump{11}{3}{black}
\chstep{11}{122}{4}{thick}\chjump{122}{4}{crd}
\chstep{122}{2101}{5}{very thick,crd}\chjump{2101}{5}{black}
\chstep{2101}{46656}{6}{thick}\chjump{46656}{6}{black}
\chstep{46656}{320000}{7}{thick}
\chlab{2}{3}{$t_4(2)=2$}{black}\chlab{11}{4}{$t_3(3)=11$}{black}
\chlab{122}{5}{$t_2(4)=122$ (new)}{crd}\chlab{2101}{6}{$t_1(5)=2101$}{black}
\chlab{46656}{7}{$t_0(6)=46656$}{black}
\node[sub,anchor=north west] at (rel axis cs:0,1.12) {(a)};
\end{semilogxaxis}
\end{tikzpicture}

\vspace{2pt}
\begin{tikzpicture}
\begin{semilogxaxis}[chstyle,height=3.6cm,xmin=100,xmax=3000000,ymin=4.5,ymax=8.7,
  ytick={5,6,7,8},xtick={100,1000,10000,100000,1000000},ylabel={$\ch(K_{7,n})$}]
\draw[densely dashed,black!45] (axis cs:100,5) -- (axis cs:1451,5);
\node[font=\scriptsize,text=black!60,anchor=south] at (axis cs:380,5) {$\le5$};
\chjump{1451}{5}{crd}
\chstep{1451}{31031}{6}{very thick,crd}\chjump{31031}{6}{black}
\chstep{31031}{823543}{7}{thick}\chjump{823543}{7}{black}
\chstep{823543}{3000000}{8}{thick}
\chlab{1451}{6}{$t_2(5)=1451$ (new)}{crd}\chlab{31031}{7}{$t_1(6)=31031$}{black}
\chlab{823543}{8}{$t_0(7)=823543$}{black}
\node[sub,anchor=north west] at (rel axis cs:0,1.15) {(b)};
\end{semilogxaxis}
\end{tikzpicture}
\caption{(a) The choice number of $K_{6,n}$ (Corollary~\ref{cor:K6}); each step is
labelled by its threshold, and the red step is new (Theorem~\ref{thm:exact}).
(b) The upper range of $\ch(K_{7,n})$: the red step $\ch(K_{7,n})\ge6$ if and only
if $n\ge1451$ is new (Theorem~\ref{thm:t25}); for $n<1451$ only
$\ch(K_{7,n})\le5$ is asserted.}
\label{fig:K6}
\end{figure}

The canonical construction does not minimize the covering number at every
list size. Complete-graph cores with isolated-list extensions give smaller
covering numbers for $3\le\ell\le5$. Incidence enumeration and exact integer
certificates establish
\[
 t_2(3)=13,\qquad t_2(4)=122,\qquad t_3(3)=11,\qquad t_2(5)=1451
\]
(Theorems~\ref{thm:exact} and~\ref{thm:t25}). The values $t_2(3)$ and $t_3(3)$
were already known (see~\cite{HJW} for the original sources, and~\cite{VSN}); to our knowledge, the values
$t_2(4)$ and $t_2(5)$ are new. The former completes the choice-number
classification of $K_{6,n}$ (Corollary~\ref{cor:K6} and Figure~\ref{fig:K6});
see~\cite[Section~6.5]{VSN} for the earlier state of the problem.
The first three thresholds have unique extremal assignments up to
isomorphism. At $t_2(5)$, the family on the $7$-vertex part is unique up to
isomorphism, but admits $2^{65}$ optimal completions on its fixed color set;
Corollary~\ref{cor:t25completions} counts their isomorphism classes by
Burnside's lemma.

The same covering formulation yields bounds independent of the intersection
pattern. Let $\Gamma_k$ be the infimum of $W_s(\cA)$ over all nonempty finite
$s$-uniform indexed families with $\delta(\cA)\le k$, allowing $s$ and the
number of lists to vary. Section~\ref{sec:fixed} establishes, for fixed $k\ge1$,
\[
 t_k(\ell)>2^{-k}\ell^\ell,\qquad
 \lim_{\ell\to\infty}\frac{t_k(\ell)}{\ell^\ell}=\Gamma_k,
 \qquad 2^{-k}\le\Gamma_k\le p^k.
\]
The limit identification is Theorem~\ref{thm:limit}. These constants are submultiplicative
(Corollary~\ref{cor:submult}). For $\cB_k$, we obtain the asymptotic expansion
of $\cov_\ell(\cB_k)$ through order $\ell^{\ell-2}$
(Theorem~\ref{thm:secondgeneral}). Theorem~\ref{thm:stability} quantifies
the effect of overlapping centers and colors outside the blocks and
characterizes asymptotic equality for nearly transversal centers.

At deficit two, the variational description admits a structural refinement.
For $\ell\ge3$, every family attaining $t_2(\ell)$ has one nontrivial
intersection component, of deficit two (Theorem~\ref{thm:connected}).
The Tutte--Berge formula~\cite{LP} restricts its intersection graph to three
possibly overlapping types: a graph with a vertex cover of size at most two
($\mathsf C$), a graph in which deleting one vertex leaves a triangle and
isolated vertices ($\mathsf T$), or a graph on at most $5$ vertices
($\mathsf S$). For type $\mathsf C$, Theorem~\ref{thm:classa} proves the sharp
strict bound $W_s>p^2$ for every finite uniform family in this class. The
remaining cases yield the exact variational reduction
\[
 \Gamma_2=\min\{p^2,\Omega_{\mathsf T},\Omega_{\mathsf S}\},
 \qquad \frac14+\frac1{1960}\le\Gamma_2\le p^2,
\]
where $\Omega_{\mathsf T}$ and $\Omega_{\mathsf S}$ are the minima of
explicit objectives over compact domains in at most $9$ and $20$
independent coordinates, respectively
(Theorem~\ref{thm:finitevar} and Corollary~\ref{cor:gamma2lower}). The same
structural classification makes the computation at $(k,\ell)=(2,5)$ tractable.

These results clarify several assertions in~\cite{ABSG}. The forced counts
$N(4,2),N(5,2),N(6,2)$ in its Table~1 should be $110,1320,19502$,
respectively. The canonical covering number exceeds the forced count for
$k=2$ and $\ell\ge3$; this fact alone does not determine the minimum over
the broader class with disjoint blocks. Remark~\ref{rem:strict} shows that
the numerical and uniqueness assertions of Conjecture~1 in~\cite{ABSG}
cannot both hold for $2\le k\le\ell$, except at $(k,\ell)=(2,2)$.
For $k=1$, the two extremal types in~\cite[Theorem~8.3]{ABSG} already
contradict its uniqueness assertion. Finally, the conditional asymptotic
argument in~\cite[Theorem~5]{ABSG} counts shared center colors with
multiplicity; Theorem~\ref{thm:stability} accounts for these overlaps and
establishes the lower bound under the stated hypotheses.

We begin with the covering criterion and its weighted extension inequality.

\section{The covering formulation}\label{sec:cover}

Write $m=\ell+k$, with $\ell\ge1$ and $k\ge0$. For $r\ge0$, let
$[r]=\{1,\dots,r\}$, with $[0]=\varnothing$; empty sums and products are
$0$ and $1$, respectively. It suffices to consider lists of size exactly
$\ell$, since larger lists may be restricted to $\ell$-subsets.

Let $\F=(L_1,\dots,L_m)$ be the indexed family of lists on $M$, with color
set $U=\bigcup_{i=1}^m L_i$. A \emph{choice set} is the image of a selection
$i\mapsto c_i\in L_i$. Every choice set is a hitting set, and every
inclusion-minimal hitting set is a choice set, since selecting a color
from each of its intersections with the lists gives a hitting subset.
A hitting set $T$ is minimal precisely when each $c\in T$ has a
\emph{private list} $L_i$, that is, $T\cap L_i=\{c\}$.
In particular, every minimal hitting set has at most $m$ colors.

For a family $\cA$ and $j\ge0$, put $h_j(\cA)=|\{T\in\cH(\cA):|T|=j\}|$.
An $\ell$-uniform family $\cA$ is \emph{admissible} if $\tau(\cA)\ge\ell$;
for $\F$ this is equivalent to $\delta(\F)\le k$. The support of a color
$c$ in an indexed family is the set of indices of the lists containing $c$;
in $\F$ it is denoted by $S(c)=\{i:c\in L_i\}$. We call a family connected
if its intersection graph is connected.

\begin{lemma}[Covering criterion]\label{lem:criterion}
An assignment of $\ell$-lists to $K_{m,n}$ with family $\F$ on $M$ is
non-colorable if and only if every member of $\cH(\F)$ contains a list
on $N$. Such an assignment exists for some $n$ if and only if $\F$
is admissible.
\end{lemma}

\begin{proof}
A proper coloring induces a choice set on $M$ containing no list on
$N$, and hence a minimal hitting subset with the same property.
Conversely, given such a minimal hitting set $T$, color each $v_i\in M$
from $T\cap L_i$ and each $u\in N$ from $L(u)\setminus T$. The two parts
then use disjoint color sets. This proves the criterion.
If $\tau(\F)<\ell$, a minimum hitting set contains no $\ell$-set.
If $\tau(\F)\ge\ell$, taking all $\ell$-subsets of $U$ as lists on $N$
satisfies the criterion.
\end{proof}

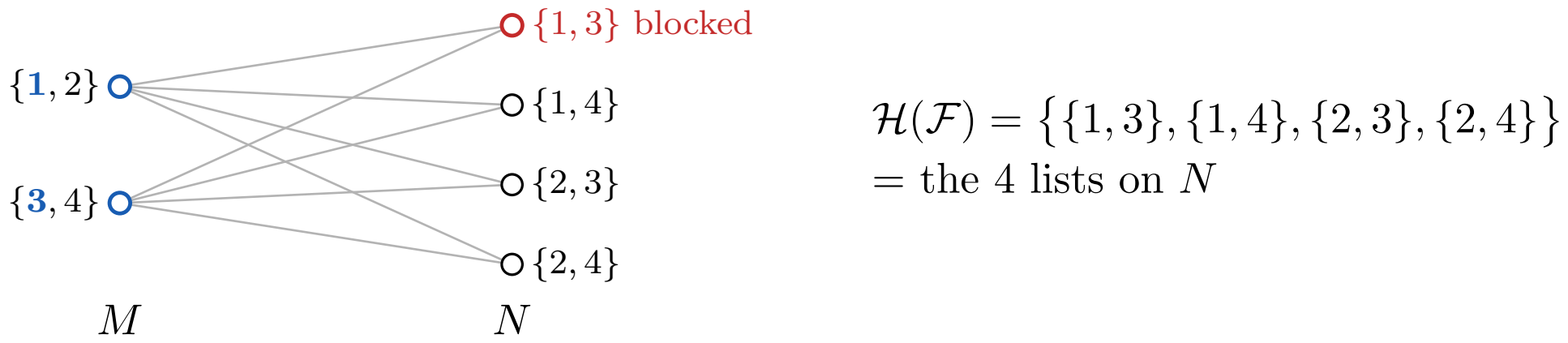
\begin{figure}[ht]
\centering
\begin{tikzpicture}[x=1cm,y=1cm]
\foreach \j/\y in {1/1.95,2/1.3,3/0.65,4/0}{\coordinate (u\j) at (3.2,\y);}
\coordinate (v1) at (0,1.45); \coordinate (v2) at (0,0.5);
\foreach \i in {1,2}{\foreach \j in {1,...,4}{\draw[black!30,line width=0.5pt] (v\i)--(u\j);}}
\node[vw,draw=cbl,line width=0.9pt,label={[lab]left:$\{\textcolor{cbl}{\mathbf1},2\}$}] at (v1) {};
\node[vw,draw=cbl,line width=0.9pt,label={[lab]left:$\{\textcolor{cbl}{\mathbf3},4\}$}] at (v2) {};
\node[vw,draw=crd,line width=0.9pt,label={[lab,text=crd]right:$\{1,3\}$ blocked}] at (u1) {};
\node[vw,label={[lab]right:$\{1,4\}$}] at (u2) {};
\node[vw,label={[lab]right:$\{2,3\}$}] at (u3) {};
\node[vw,label={[lab]right:$\{2,4\}$}] at (u4) {};
\node[sub] at (0,-0.45) {$M$}; \node[sub] at (3.2,-0.45) {$N$};
\node[font=\small,align=left,anchor=west] at (6.0,0.98)
 {$\cH(\F)=\bigl\{\{1,3\},\{1,4\},\{2,3\},\{2,4\}\bigr\}$\\[2pt]
  $=$ the $4$ lists on $N$};
\end{tikzpicture}
\caption{The covering criterion for $K_{2,4}$ with $\ell=2$. Every minimal
hitting set of the lists on $M$ is a list on $N$. Coloring $M$ by $1$ and $3$
(blue) leaves the vertex with list $\{1,3\}$ uncolorable, and every other choice
fails in the same way. Hence $K_{2,4}$ is not $2$-choosable and $t_0(2)=4$.}
\label{fig:K24}
\end{figure}

Figure~\ref{fig:K24} illustrates the criterion in the smallest nontrivial case.

For admissible $\F$, a completion may be taken as a set
$\C\subseteq\binom{U}{\ell}$: lists on $N$ not contained in $U$ and
repeated lists are redundant for the covering criterion. Thus
\begin{equation}\label{eq:min}
 t_k(\ell)=\min\{\cov_\ell(\F):\ \F\text{ an admissible family of }
 \ell+k\text{ lists of size }\ell\}.
\end{equation}
The minimum is over finitely many families up to color relabeling,
since $|U|\le\ell(\ell+k)$. A family attaining this minimum is called
\emph{extremal}; a completion of cardinality $\cov_\ell(\F)$ is
\emph{optimal}. Every $T\in\cH(\F)$ of size $\ell$ belongs to every
completion and is therefore called \emph{forced}.

\begin{theorem}[Weighted extension inequality]\label{thm:weighted}
Let $\F$ be a finite family of $\ell$-sets with color set $U$.
For every $C\subseteq U$,
\begin{equation}\label{eq:extension}
 \sum_{\substack{T\in\cH(\F)\\ C\subseteq T}}
 \ell^{|C|-|T|}\le1.
\end{equation}
If $\F$ is admissible, then
\begin{equation}\label{eq:weighted}
 \cov_\ell(\F)\ge\bigl\lceil\ell^\ell W_\ell(\F)\bigr\rceil
 =h_\ell(\F)+\Bigl\lceil\sum_{d\ge1}
 \frac{h_{\ell+d}(\F)}{\ell^d}\Bigr\rceil.
\end{equation}
For $\ell$-uniform families $\F_1$ and $\F_2$ with disjoint color sets,
$W_\ell(\F_1\sqcup\F_2)=W_\ell(\F_1)W_\ell(\F_2)$, where $\sqcup$
denotes the disjoint union of indexed families.
\end{theorem}

\begin{proof}
Fix an ordering of the lists. Starting at $S=C$, choose a color
uniformly from the first list disjoint from $S$ and adjoin it to $S$;
stop when $S$ hits every list. Each step hits a previously unhit list,
so the process terminates. Denote its terminal set by $R$.

Fix $T\in\cH(\F)$ containing $C$. Whenever $C\subseteq S\subsetneq T$,
minimality ensures that some list is disjoint from $S$, and the first
such list meets $T\setminus S$. Thus there is a path from $C$ to $T$
of length $|T|-|C|$, with probability $\ell^{|C|-|T|}$. Consequently,
\[
 \sum_{\substack{T\in\cH(\F)\\ C\subseteq T}}\ell^{|C|-|T|}
 \le \sum_{\substack{T\in\cH(\F)\\ C\subseteq T}}\Pr(R=T)\le1,
\]
proving~\eqref{eq:extension}.

For an admissible family and any completion $\C$, double counting
weighted incidences gives
\[
 \ell^\ell W_\ell(\F)
 \le\sum_{C\in\C}\sum_{\substack{T\in\cH(\F)\\ C\subseteq T}}
 \ell^{\ell-|T|}\le|\C|.
\]
The second inequality is~\eqref{eq:extension}. Minimizing over
$\C$, taking ceilings and separating the forced sets yields
\eqref{eq:weighted}. Finally, for disjoint color sets, union gives a
bijection between $\cH(\F_1)\times\cH(\F_2)$ and
$\cH(\F_1\sqcup\F_2)$, proving multiplicativity.
\end{proof}

The extension argument also characterizes equality in~\eqref{eq:extension}:
for any fixed list order, every terminal path must end at a minimal
hitting set, and each minimal hitting set containing $C$ must be reached
by exactly one path. Indeed, all paths ending at a given $T$ have the
same positive probability $\ell^{|C|-|T|}$. Since the left-hand side of
\eqref{eq:extension} is independent of the order, the characterization
holds for one list order if and only if it holds for every list order.
Moreover, a completion $\C$ satisfies $|\C|=\ell^\ell W_\ell(\F)$ if and
only if every $T\in\cH(\F)$ contains exactly one member of $\C$ and
\eqref{eq:extension} is an equality for every $C\in\C$. These conditions
follow from equality in both weighted incidence bounds above and will
be used in the extremal classifications.

An isolated list, one sharing no color with any other list, has weight
$1$ and leaves the weight unchanged when adjoined to a family.

\begin{lemma}[One-step counting]\label{lem:onestep}
Let $\F$ be admissible and $C\in\binom{U}{\ell}$. If $C$ is a hitting
set, it is minimal and no other member of $\cH(\F)$ contains it.
Otherwise, $C$ lies in at most $\ell$ members of $\cH(\F)$ of size
$\ell+1$. If equality holds, these members are exactly
$C\cup\{x\}$, with $x$ ranging over any list disjoint from $C$.
In particular,
\[
 \cov_\ell(\F)\ge h_\ell(\F)+\left\lceil
 \frac{h_{\ell+1}(\F)}{\ell}\right\rceil.
\]
\end{lemma}

\begin{proof}
Admissibility and minimality give the first assertion. If $C$ is not
a hitting set, let $\mathcal D=\{L_i:L_i\cap C=\varnothing\}$.
Every minimal hitting set of size $\ell+1$ containing $C$ has the
form $C\cup\{x\}$ with $x\in\bigcap_{D\in\mathcal D}D$.
There are at most $\ell$ such colors; equality forces all of them to
yield minimal hitting sets and all lists in $\mathcal D$ to coincide.
No forced set is contained in a larger minimal hitting set, so the
$h_{\ell+1}(\F)$ sets require at least
$\lceil h_{\ell+1}(\F)/\ell\rceil$ additional members of any completion.
\end{proof}

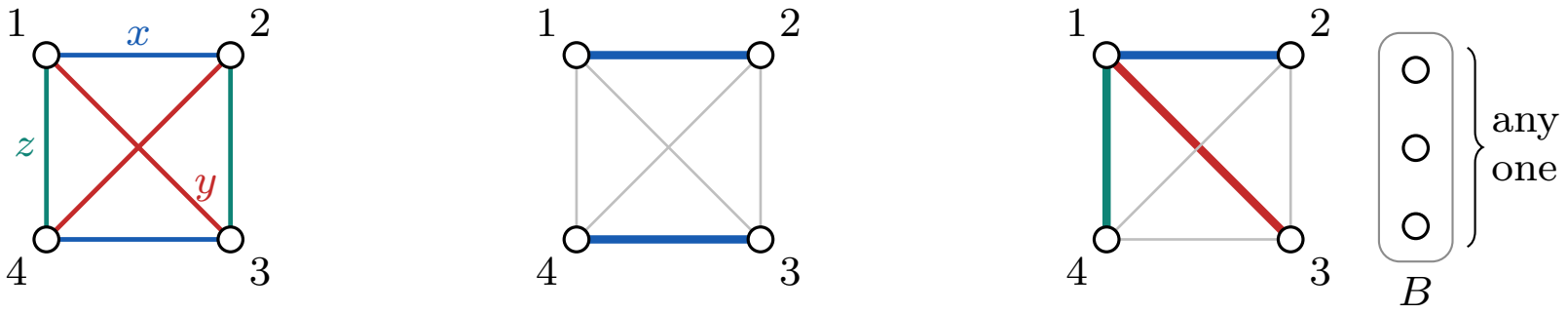
\begin{figure}[t]
\centering
\begin{tikzpicture}
\begin{scope}[xshift=0cm]
\coordinate (q1) at (0,1.25);
\coordinate (q2) at (1.25,1.25);
\coordinate (q3) at (1.25,0);
\coordinate (q4) at (0,0);
\draw[line width=0.9pt,draw=cbl] (q1) -- node[lab,text=cbl,above] {$x$} (q2);
\draw[line width=0.9pt,draw=cbl] (q3) -- (q4);
\draw[line width=0.9pt,draw=crd] (q1) -- node[lab,text=crd,pos=0.72,right=1pt] {$y$} (q3);
\draw[line width=0.9pt,draw=crd] (q2) -- (q4);
\draw[line width=0.9pt,draw=cgr] (q1) -- node[lab,text=cgr,left] {$z$} (q4);
\draw[line width=0.9pt,draw=cgr] (q2) -- (q3);
\node[vw,label={[lab]above left:$1$}] at (0,1.25) {};
\node[vw,label={[lab]above right:$2$}] at (1.25,1.25) {};
\node[vw,label={[lab]below right:$3$}] at (1.25,0) {};
\node[vw,label={[lab]below left:$4$}] at (0,0) {};
\node[sub] at (0.625,-0.85) {(a) $\K_{K_4}$, $\ell=3$};
\end{scope}
\begin{scope}[xshift=3.6cm]
\coordinate (q1) at (0,1.25);
\coordinate (q2) at (1.25,1.25);
\coordinate (q3) at (1.25,0);
\coordinate (q4) at (0,0);
\draw[line width=1.6pt,draw=cbl] (q1) -- (q2);
\draw[line width=1.6pt,draw=cbl] (q3) -- (q4);
\draw[line width=0.5pt,draw=black!25] (q1) -- (q3);
\draw[line width=0.5pt,draw=black!25] (q2) -- (q4);
\draw[line width=0.5pt,draw=black!25] (q1) -- (q4);
\draw[line width=0.5pt,draw=black!25] (q2) -- (q3);
\node[vw,label={[lab]above left:$1$}] at (0,1.25) {};
\node[vw,label={[lab]above right:$2$}] at (1.25,1.25) {};
\node[vw,label={[lab]below right:$3$}] at (1.25,0) {};
\node[vw,label={[lab]below left:$4$}] at (0,0) {};
\node[sub] at (0.625,-0.85) {(b) a matching ($h_2$)};
\end{scope}
\begin{scope}[xshift=7.2cm]
\coordinate (q1) at (0,1.25);
\coordinate (q2) at (1.25,1.25);
\coordinate (q3) at (1.25,0);
\coordinate (q4) at (0,0);
\draw[line width=1.6pt,draw=cbl] (q1) -- (q2);
\draw[line width=0.5pt,draw=black!25] (q3) -- (q4);
\draw[line width=1.6pt,draw=crd] (q1) -- (q3);
\draw[line width=0.5pt,draw=black!25] (q2) -- (q4);
\draw[line width=1.6pt,draw=cgr] (q1) -- (q4);
\draw[line width=0.5pt,draw=black!25] (q2) -- (q3);
\node[vw,label={[lab]above left:$1$}] at (0,1.25) {};
\node[vw,label={[lab]above right:$2$}] at (1.25,1.25) {};
\node[vw,label={[lab]below right:$3$}] at (1.25,0) {};
\node[vw,label={[lab]below left:$4$}] at (0,0) {};
\draw[rounded corners=4pt,draw=black!45] (1.85,-0.15) rectangle (2.35,1.4);
\node[vw] at (2.1,1.15) {};
\node[vw] at (2.1,0.62) {};
\node[vw] at (2.1,0.09) {};
\node[lab] at (2.1,-0.35) {$B$};
\draw[decorate,decoration={brace,amplitude=3pt}] (2.45,1.3) -- (2.45,-0.05) node[midway,right=3pt,lab,align=left] {any\\one};
\node[sub] at (1.0,-0.85) {(c) a star with $B$ ($h_3$)};
\end{scope}
\end{tikzpicture}
\caption{The core of Corollary~\ref{cor:K4}: vertices are lists, edges are colors, and the
letters give the three opposite-edge classes. In
$\K_{K_4}\oplus1$ a star together with any color of the block $B$ is a minimal hitting set, so
deleting that color leaves a $3$-set with three extensions.}
\label{fig:K4_edge_covers}
\end{figure}

\begin{example}\label{ex:weighted}
The weighted bound need not be attained. For the disjoint-center family
of Section~\ref{sec:two} with $\ell=3$, the profile is
$(h_3,h_4)=(12,3)$. Each $3$-subset of a size-$4$ minimal hitting set
has a unique minimal hitting-set extension, so the covering number is
$15$, whereas~\eqref{eq:weighted} gives $13$
(Theorem~\ref{thm:two} and Figure~\ref{fig:F0_construction}(c)).
In contrast, the family of Theorem~\ref{thm:complete}(i) has profile
$(h_3,h_4)=(9,12)$; deleting the isolated-block color groups its size-$4$
minimal hitting sets into $4$ classes of $3$. The corresponding
$4$ sets of size $3$, together with the $9$ forced sets, attain the weighted
bound $13$ (Figure~\ref{fig:K4_edge_covers}(c)).
\end{example}

\section{The two-center construction}\label{sec:two}

We first apply the covering criterion to the block construction with two
centers, allowing them to overlap.

\begin{figure}[t]
\centering
\begin{tikzpicture}
\begin{scope}[xshift=0cm]
\draw[rounded corners=4pt,draw=black!45] (-0.33,-0.3) rectangle (0.33,1.5);
\node[lab] at (0,-0.5) {$B_1$};
\draw[rounded corners=4pt,draw=black!45] (0.77,-0.3) rectangle (1.43,1.5);
\node[lab] at (1.1,-0.5) {$B_2$};
\draw[rounded corners=4pt,draw=black!45] (1.87,-0.3) rectangle (2.53,1.5);
\node[lab] at (2.2,-0.5) {$B_3$};
\draw[rounded corners=3pt,draw=cbl] (-0.45,1.02) rectangle (2.65,1.38);
\draw[rounded corners=3pt,draw=crd] (-0.45,0.42) rectangle (2.65,0.78);
\node[lab,text=cbl] at (2.85,1.2) {$A$}; \node[lab,text=crd] at (2.85,0.6) {$D$};
\node[vw,draw=cbl,label={[lab]right:$a_1$}] at (-0.16,1.2) {};
\node[vw,draw=crd,label={[lab]right:$d_1$}] at (-0.16,0.6) {};
\node[vw,label={[lab]right:$x_1$}] at (-0.16,0) {};
\node[vw,draw=cbl,label={[lab]right:$a_2$}] at (0.94,1.2) {};
\node[vw,draw=crd,label={[lab]right:$d_2$}] at (0.94,0.6) {};
\node[vw,label={[lab]right:$x_2$}] at (0.94,0) {};
\node[vw,draw=cbl,label={[lab]right:$a_3$}] at (2.04,1.2) {};
\node[vw,draw=crd,label={[lab]right:$d_3$}] at (2.04,0.6) {};
\node[vw,label={[lab]right:$x_3$}] at (2.04,0) {};
\node[sub] at (1.1,-0.95) {(a) $\F_0$, $\ell=3$};
\end{scope}
\begin{scope}[xshift=4.0cm]
\draw[rounded corners=4pt,draw=black!45] (-0.33,-0.3) rectangle (0.33,1.5);
\node[lab] at (0,-0.5) {$B_1$};
\draw[rounded corners=4pt,draw=black!45] (0.77,-0.3) rectangle (1.43,1.5);
\node[lab] at (1.1,-0.5) {$B_2$};
\draw[rounded corners=4pt,draw=black!45] (1.87,-0.3) rectangle (2.53,1.5);
\node[lab] at (2.2,-0.5) {$B_3$};
\draw[rounded corners=3pt,draw=cbl] (-0.45,1.02) rectangle (2.65,1.38);
\draw[rounded corners=3pt,draw=crd] (-0.45,0.42) rectangle (2.65,0.78);
\node[lab,text=cbl] at (2.85,1.2) {$A$}; \node[lab,text=crd] at (2.85,0.6) {$D$};
\node[vb,label={[lab]right:$a_1$}] at (-0.16,1.2) {};
\node[vd] at (-0.16,0.6) {};
\node[vd] at (-0.16,0) {};
\node[vd] at (0.94,1.2) {};
\node[vb,label={[lab]right:$d_2$}] at (0.94,0.6) {};
\node[vd] at (0.94,0) {};
\node[vd] at (2.04,1.2) {};
\node[vd] at (2.04,0.6) {};
\node[vb,label={[lab]right:$x_3$}] at (2.04,0) {};
\node[sub] at (1.1,-0.95) {(b) a transversal};
\end{scope}
\begin{scope}[xshift=8.0cm]
\draw[rounded corners=4pt,draw=black!45] (-0.33,-0.3) rectangle (0.33,1.5);
\node[lab] at (0,-0.5) {$B_1$};
\draw[rounded corners=4pt,draw=black!45] (0.77,-0.3) rectangle (1.43,1.5);
\node[lab] at (1.1,-0.5) {$B_2$};
\draw[rounded corners=4pt,draw=black!45] (1.87,-0.3) rectangle (2.53,1.5);
\node[lab] at (2.2,-0.5) {$B_3$};
\draw[rounded corners=3pt,draw=cbl] (-0.45,1.02) rectangle (2.65,1.38);
\draw[rounded corners=3pt,draw=crd] (-0.45,0.42) rectangle (2.65,0.78);
\node[lab,text=cbl] at (2.85,1.2) {$A$}; \node[lab,text=crd] at (2.85,0.6) {$D$};
\node[vb,label={[lab]right:$a_1$}] at (-0.16,1.2) {};
\node[vb,label={[lab]right:$d_1$}] at (-0.16,0.6) {};
\node[vd] at (-0.16,0) {};
\node[vd] at (0.94,1.2) {};
\node[vd] at (0.94,0.6) {};
\node[vw,dash pattern=on 1pt off 0.7pt,minimum size=5.6pt,label={[lab]right:$x_2$}] at (0.94,0) {};
\node[vd] at (2.04,1.2) {};
\node[vd] at (2.04,0.6) {};
\node[vb,label={[lab]right:$x_3$}] at (2.04,0) {};
\node[sub] at (1.1,-0.95) {(c) a witness};
\end{scope}
\end{tikzpicture}
\caption{The family $\F_0$ for $\ell=3$ and its two kinds of minimal hitting sets,
of sizes $3$ and $4$ (Lemma~\ref{lem:types}). In (c), the $3$-set left after deleting $x_2$ has $x_2$ as its only
minimal hitting-set extension.}
\label{fig:F0_construction}
\end{figure}
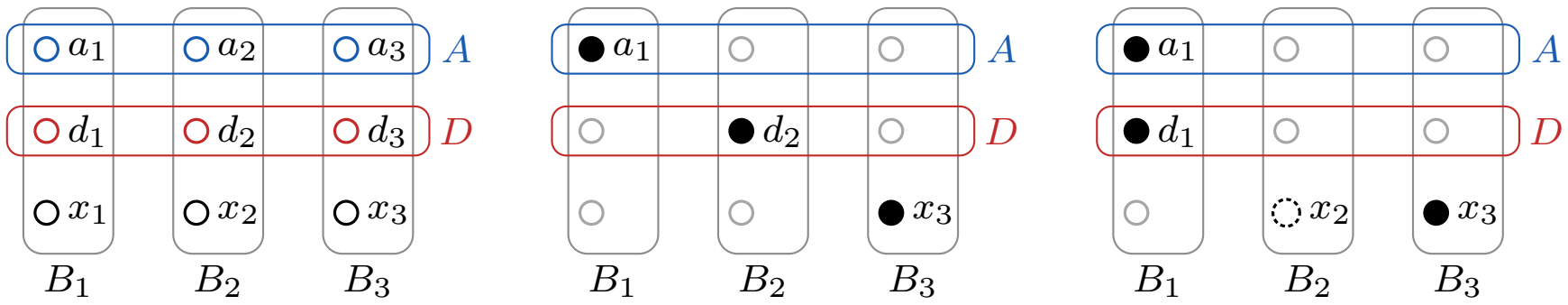

Let $\ell\ge3$, let $B_1,\dots,B_\ell$ be pairwise disjoint $\ell$-sets,
and let $A=\{a_1,\dots,a_\ell\}$ and $D=\{d_1,\dots,d_\ell\}$ be block
transversals, with $a_i,d_i\in B_i$. Put
\[
 c=|A\cap D|,\qquad q=\ell-2,\qquad
 R_i=B_i\setminus\{a_i,d_i\},\qquad r_i=|R_i|.
\]
Thus $r_i=q+1$ if $a_i=d_i$ and $r_i=q$ otherwise. The family
$\F_c=(B_1,\dots,B_\ell,A,D)$ is admissible, since every hitting set
meets the $\ell$ disjoint blocks. Its isomorphism type depends only on
$c$; for $c=0$ it is the construction of~\cite{ABSG} at $k=2$
(Figure~\ref{fig:F0_construction}).

\begin{lemma}[Minimal hitting sets]\label{lem:types}
The minimal hitting sets of $\F_c$ are precisely the following:
\begin{enumerate}
\item[(i)] block transversals meeting both centers, numbering
\[
 F_c=\ell^\ell-2(\ell-1)^\ell+(q+1)^cq^{\ell-c};
\]
\item[(ii)] for each $j$ with $a_j\ne d_j$, the \emph{witnesses}
\[
 \{a_j,d_j\}\cup\{x_i:i\ne j\},\qquad x_i\in R_i\quad(i\ne j),
\]
numbering $\prod_{i\ne j}r_i$.
\end{enumerate}
\end{lemma}

\begin{proof}
Let $T\in\cH(\F_c)$. If $T$ contains a common center color or two
colors meeting different centers in distinct blocks, then $T$ contains
a block transversal meeting both centers; by minimality it equals that
transversal. Otherwise, since $T$ meets both centers,
$T\cap(A\cup D)=\{a_j,d_j\}$ for some $j$ with $a_j\ne d_j$.
Minimality then forces exactly one color from each $R_i$, $i\ne j$,
and no further color from $B_j$.
Conversely, both configurations satisfy the private-list criterion:
singleton block representatives have their blocks as private lists,
while the two colors of a witness in $B_j$ have the centers as private
lists. The count in (i) follows by inclusion--exclusion, since
$(\ell-1)^\ell$ block transversals avoid each center and
$\prod_i r_i=(q+1)^cq^{\ell-c}$ avoid both. The count in (ii) is immediate
from the product representation.
\end{proof}

All transversals in Lemma~\ref{lem:types}(i) are forced. It remains to
cover the witnesses, which separate into independent Cartesian products.

\begin{theorem}[Exact two-center covering number]\label{thm:two}
For $\ell\ge3$,
\begin{equation}\label{eq:twoexact}
 \cov_\ell(\F_c)=F_c+
 \begin{cases}
 \ell q^{\ell-2}, & c=0,\\
 (\ell-c)(q+1)^{c-1}q^{\ell-c-1}, & 1\le c<\ell,\\
 0, & c=\ell.
 \end{cases}
\end{equation}
In particular, the canonical covering number is
\begin{equation}\label{eq:U2}
 U_2(\ell):=\cov_\ell(\F_0)=N(\ell,2)+\ell(\ell-2)^{\ell-2}.
\end{equation}
\end{theorem}

\begin{proof}
For each $j$ with $a_j\ne d_j$, identify the witnesses of block $j$
with the points of $X_j=\prod_{i\ne j}R_i$. An $\ell$-set $C$ contained
in such a witness $T$ has the form $T\setminus\{y\}$.
If $y\in\{a_j,d_j\}$, only $T$ contains $C$ among the witnesses.
Otherwise $y$ is the representative of some block $B_h$, $h\ne j$,
and the witnesses containing $C$ form a coordinate line of $X_j$ in
direction $h$, of cardinality $r_h$. Indeed, a minimal extension must
restore the representative of $B_h$ from $R_h$ by
Lemma~\ref{lem:types}. In either case $C$ contains a center color in
$B_j$ and none in any other block, so it covers no witness of another
block. No forced set is contained in a witness.

Put $R_j^*=\max_{h\ne j}r_h$. Every completion therefore requires at least
$|X_j|/R_j^*$ additional sets for block $j$. This bound is attained by
partitioning $X_j$ into all lines parallel to a direction of maximal
cardinality and deleting the representative of that block from
each witness in a line. Thus
\[
 \cov_\ell(\F_c)=F_c+\sum_{j:a_j\ne d_j}
 \frac{\prod_{i\ne j}r_i}{R_j^*}.
\]
For $c=0$ every summand is $q^{\ell-2}$; for $1\le c<\ell$ every
summand is $(q+1)^{c-1}q^{\ell-c-1}$. The sum is empty for $c=\ell$.
Finally $F_0=N(\ell,2)$ by~\eqref{eq:N}.

The equality conditions describe all optimal completions. If $R_j^*>1$, their sets covering $X_j$ correspond exactly
to partitions into coordinate lines in directions $h$ with $r_h=R_j^*$:
equality requires every such set to cover $R_j^*$ witnesses and every
witness to be covered once. Conversely, any independent choice of these
partitions gives an optimal completion. When $\ell=3$ and $c=0$, each
$X_j$ is a singleton, and any one color of its witness may be deleted.
\end{proof}

For $1\le c<\ell$, the maximal directions are precisely the $c$
blocks where the centers coincide. Hence the optimal completion on the
fixed color set is unique exactly when $c=1$ or $c=\ell$: the former
has a unique maximal direction for each witness product, and the latter
has no witnesses. If $2\le c<\ell$, or if $c=0$ and $\ell\ge4$, distinct
maximal directions give distinct parallel-line partitions; the case
$(\ell,c)=(3,0)$ admits independent deletions.

\begin{corollary}[Optimal overlap of the centers]\label{cor:overlap}
Among the families $\F_c$, the minimum covering number is $U_2(\ell)$
for $\ell\ge4$, attained only at $c=0$. For $\ell=3$, the minimum is
$15$, attained precisely at $c=0,1$.
\end{corollary}

\begin{proof}
By~\eqref{eq:twoexact}, for $1\le c\le\ell$,
\[
 \frac{\cov_\ell(\F_c)-N(\ell,2)}{q^{\ell-2}}
 =q^2\bigl((1+1/q)^c-1\bigr)+(\ell-c)(1+1/q)^{c-1}
 \ge\ell+c(q-1),
\]
where the inequality is Bernoulli's inequality. At $c=0$ the normalized
difference is $\ell$. This proves uniqueness for $q\ge2$. For $q=1$
(that is, $\ell=3$), the normalized differences at $c=0,1,2,3$ are
$3,3,5,7$, respectively.
\end{proof}

\begin{remark}\label{rem:ell2}
For $\ell=2$ with disjoint centers, the two block transversals meeting
both centers are the only minimal hitting sets and hence form the
unique completion. We set $U_2(2)=2$ (omitting the second term
of~\eqref{eq:U2} at $\ell=2$). This gives $t_2(2)\le2$, with equality
since $K_{4,1}$ is a tree and thus $2$-choosable.
\end{remark}

Even when the canonical family is fixed, its optimal completions need
not be isomorphic. The line partitions above quantify this distinction.

\begin{proposition}[Non-isomorphic optimal completions]\label{prop:noniso}
For $\ell\ge4$, let $J_\ell$ be the number of isomorphism classes of
optimal completions of $\F_0$. With $q=\ell-2$ and $\varpi(\ell)$ the
partition number,
\begin{equation}\label{eq:completioncount}
 J_\ell\ge\max\left\{\varpi(\ell)-1,\left\lceil
 \frac{2^{\ell q^{\ell-3}}}{2\ell!(q!)^\ell}\right\rceil\right\},
 \qquad \log\log J_\ell=\ell\log\ell+O(\log\ell).
\end{equation}
\end{proposition}

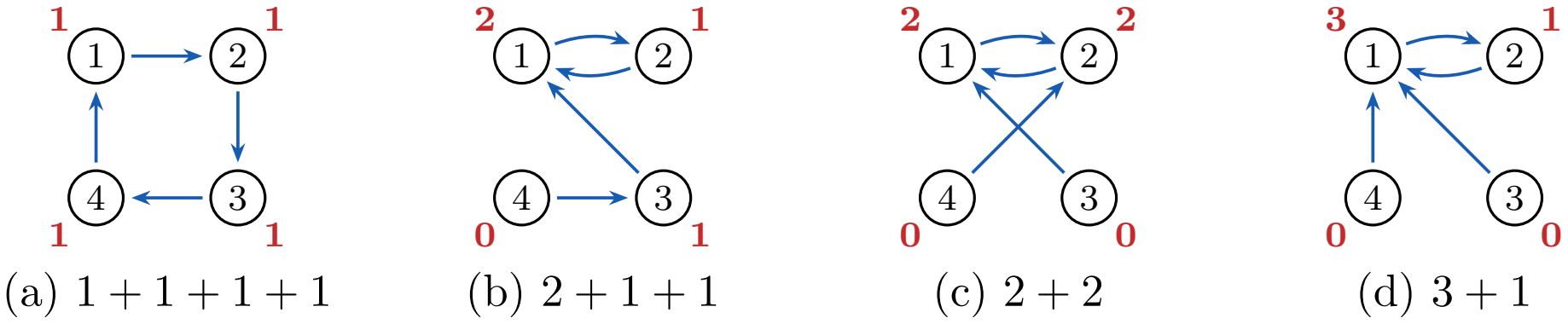
\begin{figure}[t]
\centering
\begin{tikzpicture}[nd/.style={circle,draw,fill=white,inner sep=0pt,minimum size=12pt,font=\scriptsize,line width=0.6pt},
  ind/.style={font=\scriptsize\bfseries,text=crd,inner sep=1pt}]
\newcommand{\sq}[5]{%
 \node[nd] (#1a) at (0,1.1) {$1$}; \node[nd] (#1b) at (1.1,1.1) {$2$};
 \node[nd] (#1c) at (1.1,0) {$3$}; \node[nd] (#1d) at (0,0) {$4$};
 \node[ind,above left=0pt of #1a] {#2}; \node[ind,above right=0pt of #1b] {#3};
 \node[ind,below right=0pt of #1c] {#4}; \node[ind,below left=0pt of #1d] {#5};}
\begin{scope}
\sq{a}{1}{1}{1}{1}
\draw[arr] (aa)--(ab); \draw[arr] (ab)--(ac); \draw[arr] (ac)--(ad); \draw[arr] (ad)--(aa);
\node[sub] at (0.55,-0.75) {(a) $1+1+1+1$};
\end{scope}
\begin{scope}[xshift=3.3cm]
\sq{b}{2}{1}{1}{0}
\draw[arr,bend left=20] (ba) to (bb); \draw[arr,bend left=20] (bb) to (ba);
\draw[arr] (bc)--(ba); \draw[arr] (bd)--(bc);
\node[sub] at (0.55,-0.75) {(b) $2+1+1$};
\end{scope}
\begin{scope}[xshift=6.6cm]
\sq{c}{2}{2}{0}{0}
\draw[arr,bend left=20] (ca) to (cb); \draw[arr,bend left=20] (cb) to (ca);
\draw[arr] (cc)--(ca); \draw[arr] (cd)--(cb);
\node[sub] at (0.55,-0.75) {(c) $2+2$};
\end{scope}
\begin{scope}[xshift=9.9cm]
\sq{d}{3}{1}{0}{0}
\draw[arr,bend left=20] (da) to (db); \draw[arr,bend left=20] (db) to (da);
\draw[arr] (dc)--(da); \draw[arr] (dd)--(da);
\node[sub] at (0.55,-0.75) {(d) $3+1$};
\end{scope}
\end{tikzpicture}
\caption{Optimal completions of $\F_0$ for $\ell=4$ that are pairwise
non-isomorphic (Proposition~\ref{prop:noniso}). Vertex $j$ stands for the block
$B_j$, and an arrow $j\to f(j)$ means that the witnesses of $B_j$ are covered by
lines in direction $f(j)$. The red in-degrees count, up to the factor
$q^{\ell-2}$, the completion members disjoint from each block; their nonzero
values form a partition of $4$, which an isomorphism must preserve.}
\label{fig:noniso}
\end{figure}

\begin{proof}
By the equality conditions in Theorem~\ref{thm:two}, optimal
completions of $\F_0$ correspond to independent line partitions of the
products $X_j$, since $R_j^*=q\ge2$. Since the
intersection graph on $M$ is $K_{2,\ell}$, an isomorphism preserves
the set of centers and permutes the blocks. In particular, the multiset
of the numbers of completion members disjoint from each block is invariant.

For a fixed-point-free map $f:[\ell]\to[\ell]$, partition every $X_j$
into lines in direction $f(j)$ (Figure~\ref{fig:noniso}). The number of
completion members disjoint from $B_i$ is then $q^{\ell-2}|f^{-1}(i)|$.
Every integer partition $\lambda_1+\dots+\lambda_t=\ell$ with $t\ge2$
arises as the nonzero fibre sizes of such an $f$. Indeed, take $\ell$
slots, $\lambda_i$ of label $i$ for $i\in[t]$, and match each index
$j\in[\ell]$ to a slot not labelled $j$. Hall's condition holds:
a singleton sees $\ell-\lambda_j\ge1$ slots (with $\lambda_j=0$ for
$j>t$), and any two distinct indices together see all slots.
Hall's theorem~\cite{LP} yields the required map. Distinct partitions
therefore give distinct invariants and $J_\ell\ge\varpi(\ell)-1$.

For the second bound, fix two directions in each $X_j$. Fixing the other
$\ell-3$ coordinates decomposes $X_j$ into $q^{\ell-3}$ two-dimensional
slices, each admitting two parallel-line partitions, one in either
direction. The choices are independent over slices and blocks, giving
$2^{\ell q^{\ell-3}}$ distinct completions on the fixed color set.
The automorphism group of $\F_0$ has order $2\ell!(q!)^\ell$: the
centers may be exchanged, the blocks permuted, and the $q$ residual
colors in each block permuted independently. These choices determine
every automorphism because each center color is specified by its
center and block. Dividing the number of completions by the group
order gives the second lower bound in~\eqref{eq:completioncount}.

For the upper bound, each $X_j$ has $(\ell-1)q^{\ell-2}$ coordinate
lines, of which a partition uses exactly $q^{\ell-2}$. Hence
\[
 J_\ell\le\binom{(\ell-1)q^{\ell-2}}{q^{\ell-2}}^\ell
 \le(e(\ell-1))^{\ell q^{\ell-2}}.
\]
Since $\log(2\ell!(q!)^\ell)=O(\ell^2\log\ell)$, the second lower
bound gives $\log J_\ell\ge\tfrac12(\log 2)\ell q^{\ell-3}$ for all
sufficiently large $\ell$. Taking logarithms of both bounds yields
\[
 \log(\ell q^{\ell-3})+\log\!\bigl(\tfrac12\log2\bigr)
 \le\log\log J_\ell
 \le\log(\ell q^{\ell-2})+\log\log(e(\ell-1)).
\]
Since $\log q=\log\ell+O(\ell^{-1})$, the asserted asymptotic estimate
follows.
\end{proof}

To go beyond the block-transversal construction, we next exploit the
multiplicativity of the weight under isolated-list extensions.

\section{Cores extended by isolated lists}\label{sec:isoext}

An omitted representative of an isolated list has exactly $\ell$ possible
extensions, in contrast to the witnesses in Figure~\ref{fig:F0_construction}(c).
This permits exact attainment of the weighted bound.

\begin{definition}\label{def:isoext}
For a family $\K=(K_1,\dots,K_r)$ of $\ell$-sets and an integer $b\ge0$,
write $\K\oplus b$ for the family obtained by adjoining $b$ pairwise disjoint
$\ell$-sets disjoint from $\bigcup_iK_i$. These are the \emph{isolated blocks}.
\end{definition}

\begin{theorem}[Isolated-list extension]\label{thm:isoext}
Let $r+b=\ell+k$, and let $\K$ consist of $r$ lists of size $\ell$.
If $\ell-b\le |Q|\le\ell$ for every $Q\in\cH(\K)$, then $\K\oplus b$
is admissible and
\begin{equation}\label{eq:isoext}
 \cov_\ell(\K\oplus b)=\ell^\ell W_\ell(\K)
 =\sum_{j=\max\{0,\ell-b\}}^\ell \ell^{\,\ell-j}h_j(\K).
\end{equation}
The lower condition is equivalent to $\delta(\K)\le k$; the upper
condition is automatic when $b\ge k$.
\end{theorem}

\begin{proof}
The minimal hitting sets of $\K\oplus b$ are precisely the unions
$Q\cup R$, with $Q\in\cH(\K)$ and $R$ a transversal of the isolated blocks.
In particular, $\delta(\K\oplus b)=\delta(\K)$, and the hypothesis
$\tau(\K)\ge\ell-b=r-k$ gives admissibility. By multiplicativity and
Theorem~\ref{thm:weighted},
\[
 \cov_\ell(\K\oplus b)\ge\ell^\ell W_\ell(\K).
\]
For each $Q\in\cH(\K)$, fix $\ell-|Q|$ isolated blocks and take all
$\ell$-sets formed by adjoining their transversals to $Q$. This is
possible since $0\le\ell-|Q|\le b$. The resulting family covers every
minimal hitting set and has cardinality $\sum_Q\ell^{\ell-|Q|}$:
sets arising from different $Q$ have distinct core parts.
This attains the lower bound. Finally, $|Q|\le r\le\ell$ when $b\ge k$.
\end{proof}

For cores in which each color belongs to at most two lists, the hitting-set
problem is an edge-cover problem. Let $G$ be a multigraph on $r$ vertices,
with loops allowed, such that exactly $\ell$ distinct edges are incident with
each vertex (a loop counted once). Regard the edges as colors and put
$\K_G=(E_v)_{v\in V(G)}$, where $E_v$ is the set of edges incident with $v$.
Conversely, every $\ell$-uniform family with color supports of size at most
two has this representation: a private color gives a loop and a shared color
joins its two list indices.

\begin{lemma}[Edge covers]\label{lem:edgecover}
The minimal hitting sets of $\K_G$ are precisely the edge sets of spanning
subgraphs whose components are simple nontrivial stars or isolated vertices
carrying one loop each. A cover with $j$ star components has $r-j$ edges.
Moreover, $\delta(\K_G)$ equals the maximum number of pairwise vertex-disjoint
non-loop edges of $G$; in particular, $\delta(\K_G)\le2$ for $r\le5$.
\end{lemma}

\begin{proof}
By the private-list criterion, an edge cover is minimal precisely when each
edge has an incident vertex covered by no other selected edge. Thus a selected
loop is the only selected edge at its vertex, and every selected non-loop
edge has an endpoint incident with no other selected edge. This excludes
parallel edges and forces each nontrivial component to be a star. Conversely,
each subgraph of the stated form satisfies the criterion. Summing over
components gives $r-j$ edges.

Let $\mu$ be the maximum size of a matching of non-loop edges in $G$.
Selecting one edge from each star gives a matching of size $j$, so every
minimal cover has at least $r-\mu$ edges. Conversely, extend a maximum
matching to an edge cover by choosing one incident edge for each unmatched
vertex. The resulting cover has at most $r-\mu$ edges. Hence
$\tau(\K_G)=r-\mu$, as required.
\end{proof}

For loopless cores on four vertices, equality of the incident-edge counts
forces opposite edges to have equal multiplicities: subtracting the sum
of the counts at vertices $3,4$ from that at $1,2$ gives twice the difference
of the multiplicities of $12$ and $34$, and similarly for the other pairs.
Thus the following evaluation exhausts the loopless $4$-vertex case.

\begin{corollary}[Weighted $K_4$]\label{cor:K4}
Let $\ell\ge3$, and let $G$ be the loopless multigraph on $[4]$ with
opposite-edge multiplicities $x$ on $12,34$, $y$ on $13,24$, and $z$ on
$14,23$, where $x,y,z\ge0$ are integers and $x+y+z=\ell$. Then
\[
 \cov_\ell\bigl(\K_G\oplus(\ell-2)\bigr)
 =\ell^{\ell-3}\bigl(\ell(x^2+y^2+z^2)+4xyz\bigr).
\]
The continuous relaxation of the normalized covering number,
$X^2+Y^2+Z^2+4XYZ$ with $(X,Y,Z)=(x,y,z)/\ell$, has unique minimum $13/27$
at $X=Y=Z=1/3$ on the unit simplex.
The integer minimizers are the balanced triples (entries differing by at most
one), together with the permutations of $(2,2,0)$ when $\ell=4$.
\end{corollary}

\begin{proof}
By Lemma~\ref{lem:edgecover}, the minimal covers are perfect matchings
and spanning stars, with counts $h_2=x^2+y^2+z^2$ and $h_3=4xyz$,
respectively. Theorem~\ref{thm:isoext} with $b=\ell-2$ gives the covering
number. For the continuous minimum, use the identity on $X+Y+Z=1$,
\[
\begin{aligned}
 27(X^2+Y^2+Z^2+4XYZ)-13
 &=12\sum_{\mathrm{cyc}}X(X-Y)(X-Z)\\
 &\quad+\sum_{\mathrm{cyc}}(X-Y)^2.
\end{aligned}
\]
Schur's inequality makes the first sum nonnegative, while the second
vanishes precisely at the stated minimizer.

For the integer minimum, order $x\ge y\ge z$ and put
$P(x,y,z)=x^2+y^2+z^2+4xyz/\ell$.
If $x-z\ge2$, then
\[
 P(x,y,z)-P(x-1,y,z+1)
 =2(x-z-1)(1-2y/\ell)\ge0,
\]
with equality precisely when $x=y=\ell/2$ and $z=0$.
Each such transfer strictly decreases the sum of squares, so iterating
and reordering terminates at a balanced triple. In the exceptional
zero-decrease case, the new triple, reordered, is
$(\ell/2,\ell/2-1,1)$; it is balanced for $\ell=4$, whereas for even
$\ell\ge6$ another transfer gives a strict decrease. All balanced triples
are permutations of one another, proving the assertion.
\end{proof}

The $4$-vertex evaluation suggests considering cores on $5$ vertices,
where the same deficit restriction holds but loops allow additional profiles.

\begin{figure}[t]
\centering
\begin{tikzpicture}
\begin{scope}
\foreach \i/\a in {1/45,2/135,3/225,4/315}{\coordinate (q\i) at (\a:0.95);}
\foreach \i/\j in {1/2,1/3,1/4,2/3,2/4,3/4}{\draw[line width=0.7pt] (q\i)--(q\j);}
\foreach \i in {1,...,4}{\node[vw] at (q\i) {};}
\node[vb,label={[lab]right:$B$}] at (1.35,0) {};
\node[sub] at (0.2,-1.45) {(i) $\K_{K_4}\oplus1$, $\ell=3$};
\end{scope}
\begin{scope}[xshift=4.4cm]
\foreach \i/\a in {1/90,2/162,3/234,4/306,5/18}{\coordinate (p\i) at (\a:1.0);}
\foreach \i/\j in {1/2,1/3,1/4,1/5,2/3,2/4,2/5,3/4,3/5}{\draw[line width=0.7pt] (p\i)--(p\j);}
\draw[dashed,black!40] (p4)--(p5);
\draw[line width=0.7pt] (p4) .. controls +(-75:0.7) and +(-5:0.7) .. (p4);
\draw[line width=0.7pt] (p5) .. controls +(25:0.7) and +(95:0.7) .. (p5);
\foreach \i in {1,...,5}{\node[vw] at (p\i) {};}
\node[lab,below left] at (p4) {$u$}; \node[lab,below right=2pt] at (p5) {$v$};
\node[vb,label={[lab]right:$B$}] at (1.55,0) {};
\node[sub] at (0.25,-1.45) {(ii) $\K_{G_5'}\oplus1$, $\ell=4$};
\end{scope}
\begin{scope}[xshift=9.2cm]
\foreach \i/\a in {1/90,2/162,3/234,4/306,5/18}{\coordinate (r\i) at (\a:1.0);}
\foreach \i/\j in {1/2,1/3,1/4,1/5,2/3,2/4,2/5,3/4,3/5,4/5}{\draw[line width=0.7pt] (r\i)--(r\j);}
\foreach \i/\a in {1/90,2/162,3/234,4/306,5/18}{
  \draw[line width=0.7pt] (r\i) .. controls +(\a-35:0.7) and +(\a+35:0.7) .. (r\i);}
\foreach \i in {1,...,5}{\node[vw] at (r\i) {};}
\node[vb,label={[lab]right:$B_1$}] at (1.65,0.3) {};
\node[vb,label={[lab]right:$B_2$}] at (1.65,-0.3) {};
\node[sub] at (0.3,-1.45) {(iii) $\K_{K_5^\circ}\oplus2$, $\ell=5$};
\end{scope}
\end{tikzpicture}
\caption{The cores of Theorem~\ref{thm:complete} with their isolated blocks (black); vertices are
lists and edges are colors. The covering numbers are $13$, $122$ and $1451$; (i) and (ii) are the
extremal families of Theorem~\ref{thm:exact}.}
\label{fig:cores}
\end{figure}
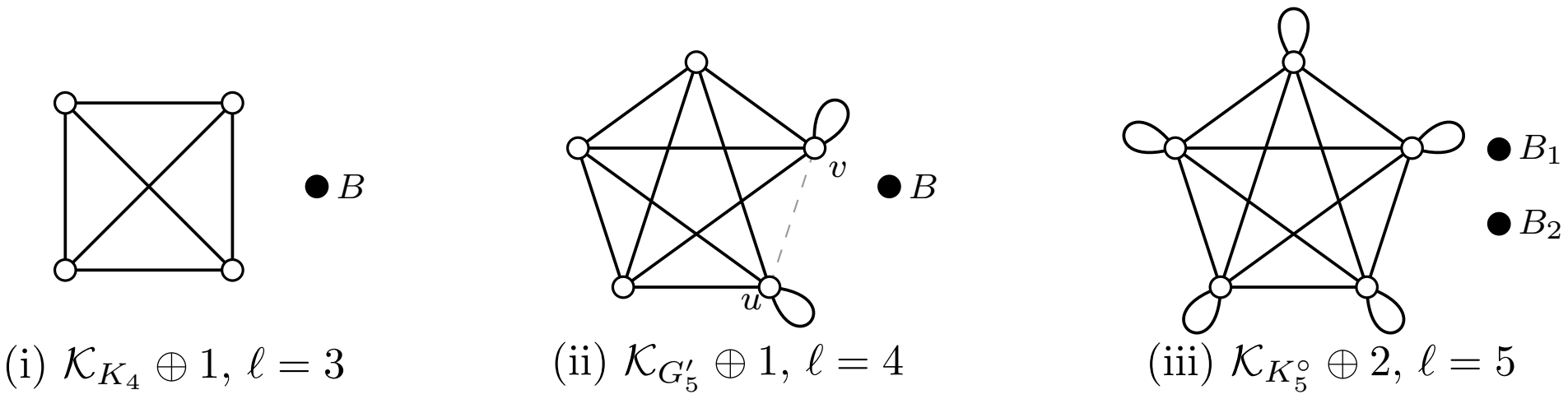

\begin{theorem}[Complete-graph cores]\label{thm:complete}
Let $G_5'$ be obtained from $K_5$ by replacing an edge $uv$ with one loop
at each of $u,v$, and let $K_5^\circ$ be $K_5$ with one loop at every vertex
(Figure~\ref{fig:cores}). Then
\begin{enumerate}
\item[(i)] $\cov_3(\K_{K_4}\oplus1)=13$;
\item[(ii)] $\cov_4(\K_{K_5}\oplus1)=125$ and $\cov_4(\K_{G_5'}\oplus1)=122$;
\item[(iii)] $\cov_5(\K_{K_5^\circ}\oplus2)=1451$.
\end{enumerate}
Consequently, $t_2(\ell)<U_2(\ell)$ for $3\le\ell\le5$.
\end{theorem}

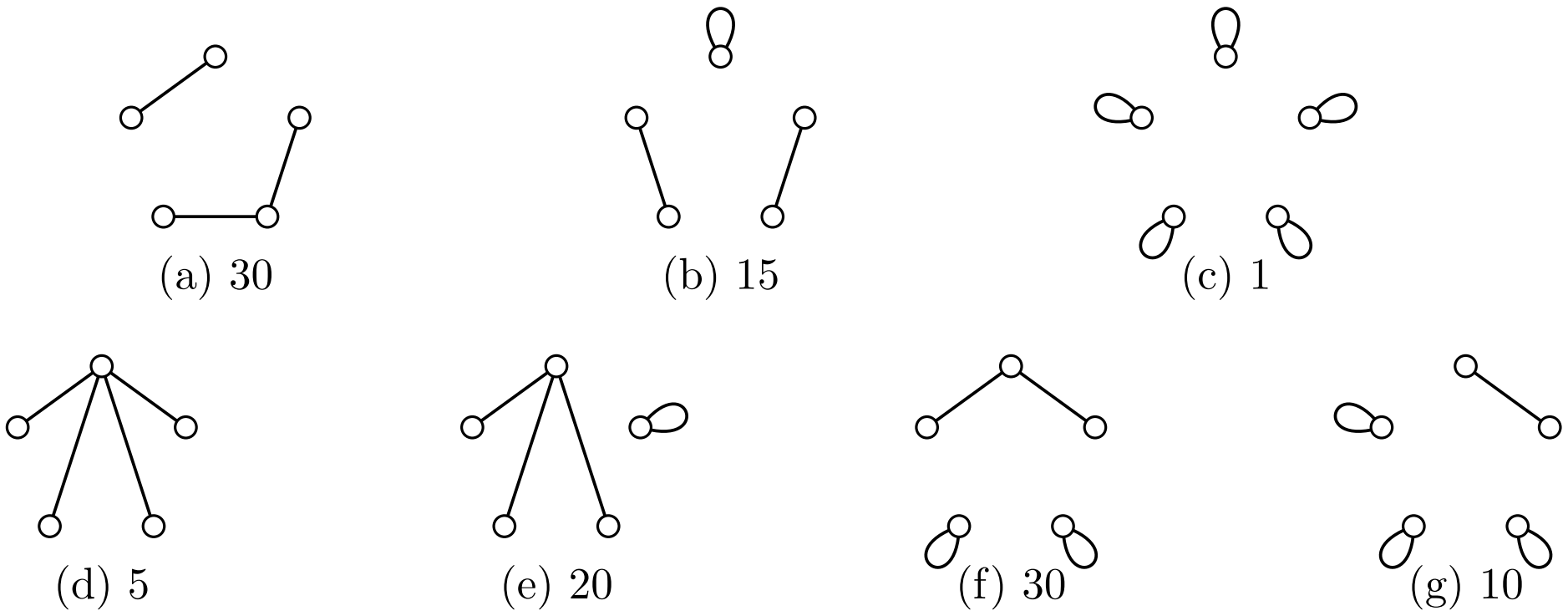
\begin{figure}[t]
\centering
\begin{tikzpicture}[ce/.style={line width=0.7pt},lp/.style={line width=0.7pt}]
\newcommand{\pent}{\foreach \i/\a in {1/90,2/162,3/234,4/306,5/18}{\coordinate (v\i) at (\a:0.7);}}
\newcommand{\lop}[2]{\draw[lp] (v#1) .. controls +(#2-35:0.62) and +(#2+35:0.62) .. (v#1);}
\newcommand{\verts}{\foreach \i in {1,...,5}{\node[vw] at (v\i) {};}}
\begin{scope}[xshift=0.9cm]
\pent \draw[ce] (v1)--(v2); \draw[ce] (v3)--(v4)--(v5); \verts
\node[sub] at (0,-1.05) {(a) $30$};
\end{scope}
\begin{scope}[xshift=4.9cm]
\pent \draw[ce] (v2)--(v3); \draw[ce] (v4)--(v5); \lop{1}{90} \verts
\node[sub] at (0,-1.05) {(b) $15$};
\end{scope}
\begin{scope}[xshift=8.9cm]
\pent \lop{1}{90}\lop{2}{162}\lop{3}{234}\lop{4}{306}\lop{5}{18} \verts
\node[sub] at (0,-1.05) {(c) $1$};
\end{scope}
\begin{scope}[yshift=-2.45cm]
\pent \draw[ce] (v1)--(v2); \draw[ce] (v1)--(v3); \draw[ce] (v1)--(v4); \draw[ce] (v1)--(v5); \verts
\node[sub] at (0,-1.05) {(d) $5$};
\end{scope}
\begin{scope}[xshift=3.6cm,yshift=-2.45cm]
\pent \draw[ce] (v1)--(v2); \draw[ce] (v1)--(v3); \draw[ce] (v1)--(v4); \lop{5}{18} \verts
\node[sub] at (0,-1.05) {(e) $20$};
\end{scope}
\begin{scope}[xshift=7.2cm,yshift=-2.45cm]
\pent \draw[ce] (v2)--(v1)--(v5); \lop{3}{234}\lop{4}{306} \verts
\node[sub] at (0,-1.05) {(f) $30$};
\end{scope}
\begin{scope}[xshift=10.8cm,yshift=-2.45cm]
\pent \draw[ce] (v1)--(v5); \lop{2}{162}\lop{3}{234}\lop{4}{306} \verts
\node[sub] at (0,-1.05) {(g) $10$};
\end{scope}
\end{tikzpicture}
\caption{The minimal hitting sets of $\K_{K_5^\circ}$ as minimal edge covers of $K_5^\circ$,
one representative of each kind with its number: $3$ colors (a, b), $5$ colors (c),
and $4$ colors (d to g).}
\label{fig:K5covers}
\end{figure}

\begin{proof}
Each core has deficit at most two by Lemma~\ref{lem:edgecover}.
In (i) and (ii), at least one vertex has no loop, so every minimal cover
contains a nontrivial star and has at most $r-1=\ell$ edges.
In (iii), $b=2$ and $r=\ell$. Thus Theorem~\ref{thm:isoext} applies in
all cases; it remains to evaluate the edge-cover profiles.

(i) Set $x=y=z=1$ in Corollary~\ref{cor:K4}.

(ii) In $K_5$, a $3$-edge minimal cover consists of an edge and a
$3$-vertex star; a $4$-edge minimal cover is a spanning star. Thus
$(h_3,h_4)=(30,5)$. By symmetry, the edge $uv$ belongs to
$3\cdot30/\binom52=9$ of the $3$-edge covers. Replacing it by the two
loops creates $6$ further $3$-edge covers, each consisting of one loop
and a perfect matching on the other four vertices. In $G_5'$, the $4$-edge
covers have exactly one nontrivial star: its order is $5$, $4$ or $3$
according as $0$, $1$ or $2$ loops are used. These cases contribute
$3$, $2\cdot4$ and $3$ covers, respectively. Hence
\[
 (h_3,h_4)=(30-9+6,\,3+8+3)=(27,14).
\]
The corresponding covering numbers are $4\cdot30+5=125$ and
$4\cdot27+14=122$.

(iii) In $K_5^\circ$, $3$-edge covers consist of an edge and a $3$-vertex
star, or two disjoint edges and a loop. Each $4$-edge cover consists of a single
nontrivial star with loops at the remaining vertices. The unique $5$-edge
cover comprises all $5$ loops. Consequently (Figure~\ref{fig:K5covers}),
\[
\begin{aligned}
 h_3&=30+5\cdot3=45,\\
 h_4&=5+5\cdot4+\binom52\cdot3+\binom52=65,\\
 h_5&=1.
\end{aligned}
\]
By~\eqref{eq:isoext}, the covering number is $5^2\cdot45+5\cdot65+1=1451$.
Comparing these constructions with~\eqref{eq:U2} gives the strict inequalities.
\end{proof}

\begin{remark}\label{rem:Kl1}
The vertex-star family of $K_{\ell+1}$ has deficit
$\lfloor(\ell+1)/2\rfloor$ by Lemma~\ref{lem:edgecover}, so for $\ell\ge5$
no isolated-list extension of this core is admissible at $k=2$.
The $5$-vertex core $K_5^\circ$ avoids this obstruction.

For $\ell=6,7$, exhaustive searches over graph cores on $5$ or $6$
vertices satisfying the hypotheses of Theorem~\ref{thm:isoext} at deficit at most two give
minima $21840$ and $383131$, respectively. For $\ell=6$, the search over
cores on $4$ or $5$ lists with supports of size at most $3$ gives
$21972$ (smaller cores can be extended by isolated lists). All these minima
exceed the corresponding $U_2(\ell)$. These restricted searches give no
unrestricted lower bound on $t_2(\ell)$; their parameters and outputs are
listed in the file \nolinkurl{supplementary_search_log.txt} of the
accompanying archive~\cite{data}.
\end{remark}

The extended cores also show that admissibility does not force the disjoint
block structure of Section~\ref{sec:two}.

\begin{corollary}[No large disjoint subfamily]\label{cor:nodisjoint}
For every $\ell\ge3$ there is an admissible family of $\ell+2$ lists of size $\ell$ with no
$\ell$ pairwise disjoint members, namely the family of Corollary~\ref{cor:K4} with $xyz>0$.
The families of Theorem~\ref{thm:complete}(ii) and (iii) have the same property.
\end{corollary}

\begin{proof}
For $xyz>0$, the intersection graph of the extended $4$-vertex core is
$K_4$ together with $\ell-2$ isolated vertices. Its independence number is
$\ell-1$. For the two families in Theorem~\ref{thm:complete}(ii), the
intersection graphs are $K_5$ and $K_5-uv$, each with one isolated vertex,
and have independence numbers $2$ and $3$, respectively. In (iii) the
intersection graph is $K_5$ with two isolated vertices, of independence
number $3$. Independence is equivalent to pairwise disjointness of the
corresponding lists.
\end{proof}

These constructions supply the upper bounds for the small thresholds.
We next establish matching lower bounds and determine the extremal families
by incidence enumeration and exact covering certificates.

\section{Exact values for small parameters}\label{sec:exact}

We conduct the search in incidence coordinates, eliminating color relabeling.
For an indexed family $\F=(L_1,\dots,L_m)$, the support multiplicities determine
$\F$ up to color relabeling. Write
$\boldsymbol z=(z_S)_{\varnothing\ne S\subseteq[m]}$, where $z_S$ is the
multiplicity of support $S$. Uniformity is equivalent to
\[
 \sum_{S\ni i}z_S=\ell\quad(i\in[m]),\qquad z_S\in\mathbb Z_{\ge0}.
\]
For $m=\ell+k$, admissibility forces $z_S=0$ whenever $|S|\ge k+2$:
a color with support $S$ extends to a hitting set of size at most
$1+m-|S|\le\ell-1$.

\begin{proposition}[Admissible supports, $k=2$]\label{prop:support}
An $\ell$-uniform family $\F$ of $m=\ell+2$ lists is admissible if and only if
\begin{enumerate}
\item[(i)] every positive support has size at most three;
\item[(ii)] the complement of each positive triple support is independent in $I(\F)$;
\item[(iii)] $I(\F)$ has no matching of size three.
\end{enumerate}
\end{proposition}

\begin{proof}
Each violation yields a choice set of size at most $m-3$: choose a common color
on four indices, on a triple and a disjoint intersecting pair, or on three
vertex-disjoint intersecting pairs, respectively, and one color on each
remaining index. Conversely, if $\tau(\F)\le m-3$, choose a color from a minimum
hitting set in each list. The nonempty classes $P$ of indices receiving the same
color partition $[m]$ and satisfy $\sum_P(|P|-1)\ge3$. Thus there is a class of
size at least four, a class of size three together with another nonsingleton
class, or at least three classes of size two. These violate (i), (ii) and (iii),
respectively, unless an earlier obstruction already occurs.
\end{proof}

For $(k,\ell)=(3,3)$, admissibility is equivalent to the absence of two
positive supports (not necessarily distinct) whose union is $[6]$.
In particular, supports of size at least $5$ are excluded: a support of
size $5$ together with any support containing the remaining index would
cover $[6]$. These tests depend only on which supports are positive.

\subsection{Integer certificates}\label{subsec:certificates}

For each of the three parameter pairs, enumerate the nonsingleton support
multiplicities in a fixed order. At support $S$, the admissible range is
$0\le z_S\le\min_{i\in S}(\ell-\sum_{R\ni i}z_R)$, with the sum over
previously assigned supports. Discard a branch as soon as its positive
supports violate the corresponding test above. Such violations persist
under adding supports. At a leaf, the singleton multiplicities are uniquely
determined by the residual row sums. Adding singletons cannot introduce
any obstruction in Proposition~\ref{prop:support}, nor can a singleton
and a support of size at most $4$ cover $[6]$. Hence this procedure
enumerates every admissible labelled incidence vector exactly once.
Permuting list indices induces the action of the symmetric group $\mathfrak S_m$ on these vectors;
we retain one lexicographic representative per orbit.

For each representative, enumerate the distinct choice sets and retain those
satisfying the private-list criterion. This gives precisely $\cH(\F)$.
Put $f=h_\ell(\F)$ and $\mathcal R=\{T\in\cH(\F):|T|>\ell\}$.
The $f$ forced sets cover no member of $\mathcal R$.
If $\mathcal R=\varnothing$, then $\cov_\ell(\F)=f$.
Otherwise, let $\Lambda$ be a positive integer and assign nonnegative integer
weights $w_T$ to $T\in\mathcal R$ such that
\[
 \sum_{\substack{T\in\mathcal R\\ C\subseteq T}}w_T\le \Lambda
 \qquad\bigl(C\in\tbinom U\ell\bigr).
\]
Summing over the non-forced members of a completion gives the certificate
\[
 \cov_\ell(\F)\ge f+\Bigl\lceil \Lambda^{-1}\sum_{T\in\mathcal R}w_T\Bigr\rceil.
\]
Three choices of weights suffice for the search. Taking $w_T=\ell^{m-|T|}$
and $\Lambda=\ell^{m-\ell}$ recovers~\eqref{eq:weighted}; taking $w_T=1$ and
$\Lambda=\max_{C\in\binom U\ell}|\{T\in\mathcal R:C\subseteq T\}|$ gives the
uniform incidence bound. The remaining certificates use stored integer
weights. Only $\ell$-subsets of members of $\mathcal R$ need be tested in
the dual constraints.

The C++ enumerator \nolinkurl{threshold_incidence_enum.cpp} gives the orbit
representatives in Table~\ref{tab:certificates}; the independent Python program
\nolinkurl{independent_incidence_count.py} reproduces the labelled counts.
The verifier \nolinkurl{threshold_certificates.py} checks the bounds, using
exact arithmetic and the $10$ integer dual vectors in
\nolinkurl{threshold_dual_certificates.json}. These files and the verification log are part of the
accompanying archive~\cite{data}. No optimization solver is required for verification.

\begin{table}[ht]
\centering\small
\caption{Labelled incidence vectors and their orbits. The $4$ certificate columns
partition the orbits by the final bound used. The retained column counts, within
these orbits, those whose bound does not exceed the target value.}
\label{tab:certificates}
\begin{tabular}{@{}lrrrrrrr@{}}
\toprule
$(k,\ell)$ & vectors & orbits & forced & weighted & counting & dual & retained\\
\midrule
$(2,3)$ & 8013    & 145  & 33  & 111  & 1  & 0 & 1\\
$(2,4)$ & 353391  & 958  & 140 & 815  & 2  & 1 & 1\\
$(3,3)$ & 1082375 & 2584 & 199 & 2361 & 15 & 9 & 1\\
\bottomrule
\end{tabular}
\end{table}

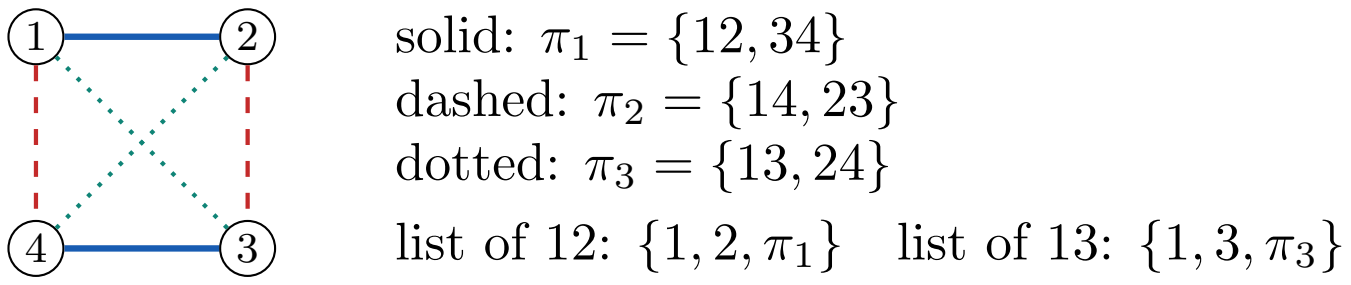
\begin{figure}[ht]
\centering
\begin{tikzpicture}[scale=1.4,v/.style={circle,draw,fill=white,inner sep=1.3pt,font=\scriptsize}]
\node[v] (1) at (0,1) {$1$}; \node[v] (2) at (1,1) {$2$};
\node[v] (3) at (1,0) {$3$}; \node[v] (4) at (0,0) {$4$};
\draw[very thick,cbl] (1)--(2); \draw[very thick,cbl] (3)--(4);
\draw[thick,dashed,crd] (2)--(3); \draw[thick,dashed,crd] (1)--(4);
\draw[thick,dotted,cgr] (1)--(3); \draw[thick,dotted,cgr] (2)--(4);
\node[font=\small,align=left,anchor=west] at (1.6,0.5)
 {solid: $\pi_1=\{12,34\}$\\ dashed: $\pi_2=\{14,23\}$\\ dotted: $\pi_3=\{13,24\}$\\[3pt]
  list of $12$: $\{1,2,\pi_1\}$\quad list of $13$: $\{1,3,\pi_3\}$};
\end{tikzpicture}
\caption{The family $\cE$ of Theorem~\ref{thm:exact}(iii): each edge of $K_4$ is a list,
consisting of its two ends and the perfect matching through it.}
\label{fig:E}
\end{figure}

For the case $(k,\ell)=(3,3)$, let $\pi_1,\pi_2,\pi_3$ be the three perfect
matchings of $K_4$ on $[4]$. Define $\cE=(\{u,v,\pi(uv)\})_{uv\in E(K_4)}$,
where $\pi(uv)$ is the unique perfect matching containing $uv$ and the vertices
and matchings are distinct colors (Figure~\ref{fig:E}).

\begin{theorem}[Exact thresholds and extremal assignments]\label{thm:exact}
The following hold, and in each case the extremal list assignment on
$K_{\ell+k,t_k(\ell)}$ is unique up to isomorphism.
\begin{enumerate}
\item[(i)] $t_2(3)=13$, attained by $\K_{K_4}\oplus1$, completed by the $9$ sets formed
by a perfect matching of $K_4$ and a color of the block, and the $4$ stars $K_{1,3}$.
\item[(ii)] $t_2(4)=122$, attained by $\K_{G_5'}\oplus1$, completed by the $108$ sets formed
by a minimal edge cover of $G_5'$ with two star components and a color of the isolated
block, and the $14$ minimal edge covers with one star component.
\item[(iii)] $t_3(3)=11$, attained by $\cE$, completed by its $11$ minimal hitting sets:
the $4$ vertex triples, the $6$ sets $\{u,v,\pi\}$ where $\pi$ contains the edge
$[4]\setminus\{u,v\}$, and $\{\pi_1,\pi_2,\pi_3\}$.
\end{enumerate}
\end{theorem}

\begin{proof}
Theorem~\ref{thm:complete} and the construction in the proof of
Theorem~\ref{thm:isoext} give the assignments
in (i) and (ii). For (iii), write $X=T\cap[4]$ for the vertex part of a minimal
hitting set $T$ of $\cE$. Every edge of $K_4-X$ requires its matching color in
$T$. If $|X|\ge3$, minimality leaves exactly three vertices and no matching.
If $|X|=2$, the complementary edge requires its matching, and the resulting
three colors are minimal because deleting either vertex exposes a triangle
with edges in all three matchings. If $|X|\le1$, such a triangle already
forces all three matching colors, which themselves hit every list. These
cases give precisely the $11$ stated minimal hitting sets, all forced.

For each parameter pair, Table~\ref{tab:certificates} shows exactly one orbit
whose certified lower bound does not exceed the constructed upper bound.
That orbit must contain the displayed family, since its covering number
is at most the target. Its certified bound equals the target, with profile
$(h_\ell,h_{\ell+1})=(9,12),(108,56)$ or $(11,0)$, respectively, and no
larger minimal hitting sets. Thus~\eqref{eq:min} gives the three threshold
values and uniqueness of the family on $M$ up to isomorphism.

It remains to establish uniqueness of the completions in (i) and (ii).
Write $\F=\K_G\oplus1$, with isolated block $B$, where $G=K_4$ or $G_5'$,
$r=|V(G)|=\ell+1$. In both cases equality holds in the one-step bound of
Lemma~\ref{lem:onestep}: there are exactly $h_{\ell+1}(\F)/\ell$ non-forced
members in an optimal completion. Since each covers at most $\ell$ of the
size-$(\ell+1)$ hitting sets, every such member $C$ must cover exactly $\ell$.
If $C$ contains a color of $B$, its core part $Q$ has $r-2$ edges and misses
some vertex $w$ (otherwise $C$ is forced). Each edge of $Q$ has a private
vertex, since $Q$ is contained in a minimal edge cover. As $Q$ covers at most
$r-1$ vertices, at least $2(r-2)-(r-1)=r-3$ edges have exactly one private
vertex in $Q$. These vertices are distinct. The vertex $w$ has at most $r-4$
non-neighbors among the other vertices of $G$; hence one of these private
vertices, say $v$, is adjacent to $w$. By Lemma~\ref{lem:onestep}, all colors
in $E_w$ must give minimal extensions of $C$, but adjoining $wv$ makes the
edge with sole private vertex $v$ redundant. This is impossible.

Consequently $C$ contains no color of $B$. Any minimal hitting set containing
$C$ is then $C\cup\{\beta\}$ with $\beta\in B$, so $C$ is a minimal core edge
cover of size $\ell$. Conversely, each such core cover must occur in the
completion, since its extensions can be covered only by a non-forced member
with that core part. Together with the forced sets, these are precisely the
completions in (i) and (ii). This completes the classification.
\end{proof}

The exact thresholds now determine both choice-number functions below
via~\eqref{eq:steps}.

\begin{corollary}\label{cor:K6}
For every $n\ge1$,
\[
\ch(K_{5,n})=
\begin{cases}
2,& n=1,\\
3,& 2\le n\le12,\\
4,& 13\le n\le174,\\
5,& 175\le n\le3124,\\
6,& n\ge3125,
\end{cases}
\qquad
\ch(K_{6,n})=
\begin{cases}
2,& n=1,\\
3,& 2\le n\le10,\\
4,& 11\le n\le121,\\
5,& 122\le n\le2100,\\
6,& 2101\le n\le46655,\\
7,& n\ge46656.
\end{cases}
\]
\end{corollary}

\begin{proof}
For $m\in\{5,6\}$, a star is $2$-choosable and $K_{m,2}$ contains the
non-$2$-choosable graph $K_{2,4}$~\cite{ERT}; hence $t_{m-2}(2)=2$.
Theorem~\ref{thm:exact} supplies the thresholds at $(k,\ell)=(2,3),(2,4),(3,3)$.
The formulas of Erd\H{o}s, Rubin and Taylor~\cite{ERT} and of Hoffman and
Johnson~\cite{HJ} give $t_1(4)=175$, $t_1(5)=2101$,
$t_0(5)=3125$ and $t_0(6)=46656$. Substitution into~\eqref{eq:steps}
gives the asserted functions.
\end{proof}

\begin{remark}\label{rem:consistency}
The function $\ch(K_{5,n})$ thus follows from $t_2(3)=13$, given by Hoffman, Johnson
and Wantland~\cite{HJW}, together with the formulas of Erd\H{o}s, Rubin and Taylor
and of Hoffman and Johnson. For $K_{6,n}$, the $3$-choosability boundary was also
known~\cite{HJW}: bipartite graphs on at most $13$ vertices are
$3$-choosable~\cite{HMT}, and $\ch(K_{6,n})=3$ for $8\le n\le10$.
The new information is the transition at $n=122$.
\end{remark}

Having determined these finite thresholds, we turn to bounds uniform in the
list size, with the deficit held fixed.

\section{Bounds for fixed deficit}\label{sec:fixed}

The matching number will constrain the possible intersection graphs in
Section~\ref{sec:structure}. Write $\nu(G)$ for the matching number of $G$.

\begin{lemma}[Matching obstruction]\label{lem:matching}
For any finite family $\cA$ of nonempty lists,
$\nu(I(\cA))\le\delta(\cA)$.
\end{lemma}

\begin{proof}
For a matching of size $j$ in $I(\cA)$, choose a common color for each matched
pair and one color from each unmatched list. The resulting hitting set has size at most
$|\cA|-j$.
\end{proof}

\begin{theorem}[Random-order inequality]\label{thm:lower}
Let $\cA=(A_1,\dots,A_r)$ be a nonempty indexed family of finite nonempty sets,
and assign each color $c\in\bigcup_i A_i$ a positive real weight $x_c$ such that
$\sum_{c\in A_i}x_c=1$ for every $i$. For $T\in\cH(\cA)$ put
$w(T)=\prod_{c\in T}x_c$ and $q(T)=r-|T|$. Then
\begin{equation}\label{eq:randomorder}
 \sum_{T\in\cH(\cA)}\left(2^{q(T)}w(T)\left(1-\frac{q(T)}r w(T)\right)\right)\ge1.
\end{equation}
The inequality remains valid with $\min_{c\in T}x_c$ in place of $w(T)$
in the parenthetical factor. In particular, if $d=\delta(\cA)$, then $\sum_T w(T)\ge2^{-d}$, with strict inequality
when $d>0$. For a uniform family this gives
\begin{equation}\label{eq:weightlower}
 W_s(\cA)\ge2^{-\delta(\cA)},\qquad
 t_k(\ell)\ge\left\lfloor\frac{\ell^\ell}{2^k}\right\rfloor+1\quad(k\ge1).
\end{equation}
\end{theorem}

\begin{proof}
Independently sample a color $Y_i$ from each indexed list $A_i$, with
$\Pr(Y_i=c)=x_c$, and a uniform permutation of $[r]$. Scan the lists in
this order, adjoining $Y_i$ precisely when $A_i$ is still unhit. The
terminal set $R$ hits every list.

Fix $T\in\cH(\cA)$, put $q=q(T)$ and $w=w(T)$, and designate a private
list $L_c$ for each $c\in T$. The remaining $q$ indexed lists form a
family $\mathcal D$. On the event $T\subseteq R$, the lists at which the
colors of $T$ are adjoined define an injection $f:T\to\cA$ with
$c\in f(c)$. Here and below the lists are distinguished by their indices.
Let $S_f=f(T)\cap\mathcal D$, and let $\pi_f$ be the relative order of
the colors induced by the scan order on $f(T)$.

An order $\pi$ of $T$ is compatible with $f$ if, for each $D\in S_f$,
$f^{-1}(D)$ is the first color of $T\cap D$ in $\pi$. Compatibility is
necessary for the selections to follow $f$, since otherwise $D$ is
already hit. For a given pair $(S,\pi)$ there is at most one compatible
injection with $S_f=S$: its values on $S$ are prescribed by the first
colors of the intersections, and every other color must be selected at
its designated private list. Thus, writing $\mathcal O_f$ for the
compatible orders, we have
\[
 \sum_{f:S_f=S}|\mathcal O_f|\le |T|!.
\]

Put $\eta(T)=\min_{c\in T}x_c$. Conditional on
the scan order, the prescribed samples at the lists in $f(T)$ have joint
probability $w$. On the event that $f$ is realized, if the first scanned
list lies outside $f(T)$, its sampled color must lie outside $T$, since
otherwise that list would belong to $f(T)$. This condition is independent
of the other samples and has probability at most $1-\eta(T)$.
This first-list event has probability $q/r$, independently of the
uniform relative order $\pi_f$. Consequently the probability of
realizing $f$ is at most
\[
 \frac{|\mathcal O_f|}{|T|!}\,w\left(1-\frac qr\eta(T)\right).
\]
Summing first over injections with $S_f=S$ and then over the $2^q$
subsets of $\mathcal D$ gives
\[
 \Pr(T\subseteq R)\le 2^q w\left(1-\frac qr\eta(T)\right).
\]
Every list meets $T$, and $x_c\le1$ for every color, so $\eta(T)\ge w(T)$.
Since $R$ contains a minimal hitting set, the union bound proves the
stronger inequality, and hence~\eqref{eq:randomorder}. Now, with $d=\delta(\cA)$, we have $q(T)\le d$ for all $T$, and hence
$1\le2^d\sum_T w(T)$; if $d>0$, the correction term for a minimum
hitting set is positive, making this last inequality strict.
Taking $x_c=1/s$ gives the weight bound in~\eqref{eq:weightlower}.
For an admissible family of $\ell+k$ lists, $d\le k$, so
$W_\ell>2^{-k}$ for $k\ge1$. The threshold bound follows from
Theorem~\ref{thm:weighted} and~\eqref{eq:min}.
\end{proof}

For an $s$-uniform family, $\eta(T)=1/s$. The preceding proof therefore
gives $1\le\sum_T 2^{q(T)}s^{-|T|}(1-q(T)/(rs))$. The coefficient
$2^q(1-q/(rs))$ is nondecreasing for $0\le q\le r-1$, since its forward
difference is $2^q(1-(q+2)/(rs))\ge0$ for $q\le r-2$. Taking
$d=\delta(\cA)$ and then $r=\ell+k$, $s=\ell$, $d\le k$ yields
\[
 W_s(\cA)\ge\frac{1}{2^d(1-d/(rs))},\qquad
 t_k(\ell)\ge\left\lceil\frac{\ell^\ell}{2^k(1-k/(\ell(\ell+k)))}\right\rceil.
\]

To complement these lower bounds, we return to the block construction,
now with an arbitrary number of disjoint centers.

For $\ell\ge k\ge1$, let $B_1,\dots,B_\ell$ be disjoint $\ell$-sets, choose distinct colors
$b_{1j},\dots,b_{kj}\in B_j$ in each block, and put $A_i=\{b_{ij}:j\in[\ell]\}$; the centers
$A_1,\dots,A_k$ are pairwise disjoint transversals of the blocks.
Write $\cB_k$ for this canonical family (with $\ell$ implicit); thus $\cB_2=\F_0$
in the notation of Section~\ref{sec:two}. Write $\stirling kb$ for a
Stirling number of the second kind and $(\ell)_b=\ell(\ell-1)\cdots(\ell-b+1)$.

\begin{theorem}[Completion of the block family]\label{thm:upper}
For $\ell\ge k\ge1$,
\[
N(\ell,k)\le\cov_\ell(\cB_k)\le N(\ell,k)+\ell^{\ell-k}\sum_{b=1}^{k-1}(\ell)_b\stirling kb.
\]
\end{theorem}

\begin{proof}
The hitting sets of size $\ell$ are the block transversals meeting every $A_i$; they are
forced and number $N(\ell,k)$. Let $T$ be a hitting set. For each $i$ choose
$b_{i,f(i)}\in T\cap A_i$, where $f:[k]\to[\ell]$, and let $b=|f([k])|$. These $k$ colors are
distinct, and together with one color of $T$ from each block outside $f([k])$ they form a
hitting subset of $T$ with $\ell+k-b$ colors, a forced set when $b=k$. For $b<k$ fix in
advance, for each $f$, a set of $k-b$ blocks outside $f([k])$ and omit their
representatives; this leaves an $\ell$-subset of $T$ formed by these $k$ colors and one color from
each of $\ell-k$ prescribed blocks. For fixed $f$ there are $\ell^{\ell-k}$ such sets, and
$(\ell)_b\stirling kb$ maps have image of size $b$.
\end{proof}

\begin{corollary}[Order of growth]\label{cor:theta}
For fixed $k\ge1$ and $\ell\to\infty$,
\[
\frac{\ell^\ell}{2^k}< t_k(\ell)\le\cov_\ell(\cB_k)=p^k\ell^\ell+O_k(\ell^{\ell-1}).
\]
In particular $t_k(\ell)=\Theta_k(\ell^\ell)$.
\end{corollary}

\begin{proof}
For fixed $j\le k$, $(1-j/\ell)^\ell=e^{-j}+O_k(\ell^{-1})$, so
$N(\ell,k)=\ell^\ell\bigl(p^k+O_k(\ell^{-1})\bigr)$ by the binomial theorem, and the sum in
Theorem~\ref{thm:upper} is $O_k(\ell^{\ell-1})$ because $(\ell)_b\le\ell^{k-1}$ for $b<k$.
\end{proof}

The next refinement separates the minimal hitting sets by cardinality.
The first additional layer consists of the sets of size $\ell+1$.

\begin{lemma}\label{lem:h1}
Let $\ell\ge k\ge2$. A set $T$ is a minimal hitting set of $\cB_k$ of size $\ell+1$ if and only if,
for some block $j$ and some $i\ne i'$, $T\cap B_j=\{b_{ij},b_{i'j}\}$, $T$ has exactly one color
in every other block, none of these lies in $A_i\cup A_{i'}$, and $T$ meets every other
$A_{i''}$. Consequently
\begin{equation}\label{eq:h1}
h_{\ell+1}(\cB_k)=\ell\binom k2\sum_{j=0}^{k-2}(-1)^j\binom{k-2}{j}(\ell-2-j)^{\ell-1}.
\end{equation}
More generally, for $T\in\cH(\cB_k)$ and any selection
$b_{i,f(i)}\in T\cap A_i$, one has $|f([k])|=\ell+k-|T|$.
\end{lemma}

\begin{proof}
A hitting set of $\cB_k$ is minimal precisely when each color in a
multiply occupied block belongs to a center and is its sole representative:
colors in singly occupied blocks have their blocks as private lists,
and a color in any other block can have only a center as a private list.
For $|T|=\ell+1$, there is exactly one doubled block. Its two colors
represent distinct centers, which must be avoided in all other blocks.
Choosing the doubled block and the two centers, then applying
inclusion--exclusion to the remaining $k-2$ centers, gives~\eqref{eq:h1}.

For the general assertion, the selected center colors together with
one representative from each block outside $f([k])$ form a hitting
subset of $T$ of size $\ell+k-|f([k])|$. Minimality forces equality
with $T$.
\end{proof}

For the full cardinality distribution, let $a(r,b)$ be the number of partitions of
$[r]$ into $b$ parts, each of size at least two (with $a(0,0)=1$).

\begin{proposition}[Cardinality distribution]\label{prop:fullprofile}
For $\ell\ge k\ge1$ and $0\le d\le k-1$,
\begin{equation}\label{eq:fullprofile}
 h_{\ell+d}(\cB_k)=
 \sum_{\substack{0\le b\le d\\r=b+d\le k}}
 (\ell)_b\binom{k}{r}a(r,b)
 \sum_{j=0}^{k-r}(-1)^j\binom{k-r}{j}(\ell-r-j)^{\ell-b}.
\end{equation}
There are no larger minimal hitting sets. For fixed $k$, each of these counts
is $O_k(\ell^\ell)$.
\end{proposition}

\begin{proof}
For $k=1$ the formula reduces to $h_\ell=N(\ell,1)$, with no larger
minimal hitting sets, by the private-list criterion. Assume $k\ge2$.
By the private-list characterization in the proof of Lemma~\ref{lem:h1}, the colors
in multiply occupied blocks represent distinct centers. If there are
$b$ such blocks containing $r$ colors, then $r-b=d$; partition these $r$ centers
into $b$ parts of size at least two and assign the parts injectively to blocks.
The remaining $\ell-b$ blocks have one color each, avoiding the $r$ centers
already represented in the multiply occupied blocks and meeting all remaining
centers. Inclusion--exclusion counts those choices by the inner sum.
Conversely all the resulting sets are minimal by the private-list criterion.
If $d>0$, then $b\ge1$ and $r\le k$ give $d\le k-1$. The order estimate follows
from $(\ell)_b\le\ell^b$ and the upper bound $\ell^{\ell-b}$ on the inner count.
\end{proof}

The following refinement uses the additional covering constraints imposed by
minimal hitting sets of sizes $\ell+1$ and $\ell+2$.

\begin{theorem}[Third-order asymptotics]\label{thm:secondgeneral}
Put $x=e^{-1}$, so that $p=1-x$. For every fixed $k\ge1$, as $\ell\to\infty$,
\begin{align}
 \frac{\cov_\ell(\cB_k)}{\ell^\ell}
 &=p^k+\frac{kxp^{k-1}}{2\ell}+\frac{\kappa_k}{\ell^2}+O_k(\ell^{-3}),\label{eq:thirdorder}\\
 \kappa_k&=\frac{5k}{24}xp^{k-1}
 +\frac74\binom{k}{2}x^2p^{k-2}+3\binom{k}{3}x^3p^{k-3}.\nonumber
\end{align}
\end{theorem}

\begin{proof}
For $k=1$, the result follows by expanding $1-(1-1/\ell)^\ell$. Assume $k\ge2$ and take
$\ell\ge k+3$. Write $H_d=h_{\ell+d}(\cB_k)$ for this proof. We first establish
\begin{equation}\label{eq:thirdcover}
 \cov_\ell(\cB_k)=N(\ell,k)+\frac{H_1}{\ell-2}+\frac{H_2}{\ell^2}
 +O_k(\ell^{\ell-3}).
\end{equation}
For an $\ell$-set $C$, let $n_d(C)$ count its minimal hitting-set supersets of size
$\ell+d$. We claim
\begin{equation}\label{eq:thirddual}
 \frac{n_1(C)}{\ell-2}+\frac{n_2(C)}{\ell^2}\le1.
\end{equation}
If $n_1(C)=0$, this follows from~\eqref{eq:extension}. Otherwise, by
Lemma~\ref{lem:h1}, $C$ is obtained by deleting one color from a hitting
set with one doubled block. Any new color in a minimal extension that
occupies a multiply occupied block must be the sole representative of
its center; in particular, that center must be missed by $C$.

If $C$ is a block transversal, it misses exactly one center. Thus
$n_2(C)=0$ and $n_1(C)\le k-1$, since the receiving block must contain
the sole representative of another center. Otherwise $C$ has one
empty and one doubled block. If it meets every center, any minimal
extension fills only the empty block, avoiding the two centers of the
doubled block. Thus $n_1(C)\le\ell-2$ and $n_2(C)=0$. If $C$ misses a
center, it misses exactly one; the $1$-color extension, if it exists,
is prescribed. A $2$-color extension must fill the empty block once
and add the missing center color to an occupied block (two new colors
in the same block would require two missing centers). The receiving
block is either the doubled block or one containing a sole
representative of another center. Hence $n_1(C)\le1$ and
$n_2(C)\le k\ell$. In all cases~\eqref{eq:thirddual} follows from
$\ell\ge k+3$, since $1/(\ell-2)+k/\ell\le1$.
No forced set lies in a larger minimal hitting set. Assign weight $(\ell-2)^{-1}$ to
each size-$(\ell+1)$ minimal hitting set and $\ell^{-2}$ to each size-$(\ell+2)$ one.
By~\eqref{eq:thirddual}, a non-forced member of a completion covers weight at most one;
therefore at least $H_1/(\ell-2)+H_2/\ell^2$ such members are required. This gives the
lower bound in~\eqref{eq:thirdcover}.

For the upper bound, fix the doubled block and its two centers in a size-$(\ell+1)$
minimal hitting set. The remaining coordinates are words of length $\ell-1$ on an
alphabet of $\ell-2$ symbols, required to contain the $k-2$ other center symbols.
Here a common alphabet is obtained by identifying the colors of each center across the
blocks and labelling arbitrarily, in each block, the colors that lie in no center. Partition these words into
coordinate lines as follows. If the coordinates after the first contain all required
symbols, use the full line varying the first coordinate. Otherwise, exactly one
required symbol is missing from the remaining coordinates, and the first coordinate
is that symbol. Fix it, delete it from the alphabet and from the required set, and
repeat on the remaining coordinates. The number of coordinates always exceeds the
number of required symbols. The recursion gives a partition into lines of length
at least $\ell-k$, and the lines in the first case have length $\ell-2$.
For each fixed doubled block and pair of centers, at most
$(k-2)(\ell-2)^{\ell-2}$ words lie outside the first case. Thus, over all doubled blocks
and pairs, only $O_k(\ell^{\ell-1})$ sets require the recursive treatment. Replacing
each line by the $\ell$-set common to its members covers the size-$(\ell+1)$ sets using at most
\[
 \frac{H_1}{\ell-2}+O_k(\ell^{\ell-1})\left(\frac1{\ell-k}-\frac1{\ell-2}\right)
 =\frac{H_1}{\ell-2}+O_k(\ell^{\ell-3})
\]
lists.

For size-$(\ell+2)$ minimal hitting sets, fix the multiply occupied blocks, their
center colors, and, in each singleton block, its center color or the condition
that its color lies in no center; call the singleton blocks of the second kind free. Each
resulting class is a product with $\ell-k$ choices at every free block. If at least two free blocks are present,
deleting the colors at two fixed ones covers the class at a cost of one list per
$(\ell-k)^2$ members. The classes with fewer than two free blocks contain
in total $O_k(\ell^4 k^\ell)=o(\ell^{\ell-3})$ members: there are at most two multiply
occupied blocks and at most one free block, with at most $\ell$
choices for its color. Cover these exceptional sets individually. By Proposition~\ref{prop:fullprofile},
$H_2=O_k(\ell^\ell)$, so the size-$(\ell+2)$ sets are covered using at most
$H_2/(\ell-k)^2+o(\ell^{\ell-3})=H_2/\ell^2+O_k(\ell^{\ell-3})$ lists.
Finally, by Lemma~\ref{lem:h1}, a selection of center colors from a minimal
hitting set of size at least $\ell+3$ occupies at most $k-3$ blocks.
The construction of Theorem~\ref{thm:upper} for these maps uses
$O_k(\ell^{\ell-3})$. Adding the forced sets proves~\eqref{eq:thirdcover}.

For the expansion of~\eqref{eq:thirdcover}, write $F(x)=(1-x)^k$,
$D=x\,d/dx$ and $G=x^2F''/2$. Using
\[
 (1-j/\ell)^\ell=e^{-j}\left(1-\frac{j^2}{2\ell}
 +\frac{j^4/8-j^3/3}{\ell^2}+O_k(\ell^{-3})\right),
\]
we obtain from~\eqref{eq:N}, \eqref{eq:h1} and~\eqref{eq:fullprofile},
respectively, with all functions evaluated at $x=e^{-1}$,
\begin{align*}
 \frac{N(\ell,k)}{\ell^\ell}
 &=F-\frac{D^2F}{2\ell}
   +\frac{(D^4/8-D^3/3)F}{\ell^2}+O_k(\ell^{-3}),\\
 \frac{H_1}{(\ell-2)\ell^\ell}
 &=\frac{G}{\ell}+\frac{(2+D-D^2/2)G}{\ell^2}+O_k(\ell^{-3}),\\
 \frac{H_2}{\ell^{\ell+2}}
 &=\frac{-x^3F^{(3)}/6+x^4F^{(4)}/8}{\ell^2}+O_k(\ell^{-3}).
\end{align*}
The last line corresponds to a triple in one block or pairs in two
blocks. Substitution into~\eqref{eq:thirdcover} cancels the $F''$ term
at order $\ell^{-1}$ and the $F^{(4)}$ term at order $\ell^{-2}$, leaving
\[
 F-\frac{xF'}{2\ell}
 +\frac{-5xF'/24+7x^2F''/8-x^3F^{(3)}/2}{\ell^2}
 +O_k(\ell^{-3}).
\]
Evaluating the derivatives of $(1-x)^k$ gives~\eqref{eq:thirdorder};
terms with zero binomial coefficients are interpreted as zero.
\end{proof}

\begin{table}[ht]
\centering\small
\caption{Coefficients through order $\ell^{-2}$ of $\cov_\ell(\cB_k)/\ell^\ell$
(Theorem~\ref{thm:secondgeneral}), with $p=1-e^{-1}$.}
\label{tab:second}
\begin{tabular}{@{}lllll@{}}
\toprule
$k$ & $1$ & $2$ & $3$ & $4$\\
\midrule
leading coefficient $p^k$ & $0.63212$ & $0.39958$ & $0.25258$ & $0.15966$\\
second-order coefficient $\tfrac k2e^{-1}p^{k-1}$ & $0.18394$ & $0.23254$ & $0.22049$ & $0.18584$\\
third-order coefficient $\kappa_k$ & $0.07664$ & $0.33373$ & $0.69036$ & $1.02290$\\
\bottomrule
\end{tabular}
\end{table}

For $k=2$, $\kappa_2=5e^{-1}/12+4e^{-2}/3$, in agreement with~\eqref{eq:U2}
(Table~\ref{tab:second}).

\begin{remark}\label{rem:strict}
For $2\le k\le\ell$ other than $(k,\ell)=(2,2)$, Lemma~\ref{lem:h1} gives minimal
hitting sets of size $\ell+1$: put two center colors in one block, represent each
remaining center in a different block, and fill the remaining blocks with colors
outside the two selected centers. None of these hitting sets contains a forced set. Thus $N(\ell,k)<\cov_\ell(\cB_k)$,
contradicting the conjunction of the numerical and uniqueness assertions of
Conjecture~1 in~\cite{ABSG}. In particular, $t_2(3)=13>N(3,2)$ and
$t_2(4)=122>N(4,2)$. Theorem~\ref{thm:t25} gives $N(5,2)<t_2(5)=1451<U_2(5)$.
\end{remark}

\subsection{Nearly transversal centers}\label{subsec:stability}

The canonical expansion presumes disjoint transversal centers. We next
allow overlap and colors outside the blocks, and quantify the resulting
change in the leading term.

\begin{theorem}[Asymptotic covering number and stability]\label{thm:stability}
Fix $k\ge1$ and let $\ell\to\infty$. Let $\F=\F(\ell)$ consist of pairwise
 disjoint $\ell$-sets $B_1,\dots,B_\ell$ and $\ell$-sets $A_1,\dots,A_k$
with $|A_i\cap B_j|\le1$ for all $i,j$. Write $U=\bigcup_j B_j$ and put
\[
 \xi=\sum_i|A_i\setminus U|,\qquad
 d_I=\left|U\cap\bigcup_{i\in I}A_i\right|\quad(I\subseteq[k]).
\]
Then
\begin{equation}\label{eq:nearcomplete}
 \frac{\cov_\ell(\F)}{\ell^\ell}
 =\sum_{I\subseteq[k]}(-1)^{|I|}e^{-d_I/\ell}
   +O_k\left(\frac{1+\xi}{\ell}\right).
\end{equation}
If $\xi=o(\ell)$, the normalized covering number has lower limit at
least $p^k$, and converges to $p^k$ if and only if
$|A_i\cap A_{i'}\cap U|=o(\ell)$ for all $i\ne i'$. More precisely,
for $k\ge2$, putting $\omega=\max_{i<i'}|A_i\cap A_{i'}\cap U|$, one has
\[
 \frac{\cov_\ell(\F)}{\ell^\ell}\ge
 p^k+p^{k-2}e^{-2}(e^{\omega/\ell}-1)
 -O_k\left(\frac{1+\xi}{\ell}\right).
\]
\end{theorem}

\begin{proof}
Let $P_\ell$ denote the probability that a uniform block transversal
meets every center. The $\ell^\ell P_\ell$ such transversals are forced.
By inclusion--exclusion,
\[
 P_\ell=\sum_{I\subseteq[k]}(-1)^{|I|}\prod_j(1-a_{I,j}/\ell),
 \qquad a_{I,j}=\left|B_j\cap\bigcup_{i\in I}A_i\right|.
\]
Since $a_{I,j}\le k$ and $\sum_j a_{I,j}=d_I$, the products equal
$e^{-d_I/\ell}(1+O_k(\ell^{-1}))$, uniformly in the centers.

For a hitting set $T$ containing no forced transversal, select
$c_i\in T\cap A_i$ for every $i$. Put $D=\{c_1,\dots,c_k\}$, $d=|D|$
and let $b$ count the blocks meeting $D$. Necessarily $d>b$, since
otherwise $D$ extends within $T$ to a forced transversal. For each
possible $D$, omit a prescribed set of $d-b$ blocks disjoint from $D$;
then $D$ together with one representative from each of the remaining
$\ell-d$ blocks not meeting $D$ gives an $\ell$-subset of $T$.
There are at most $\ell^{\ell-d}$ such sets for fixed $D$.
The inequality $d>b$ requires either an outside color (at most $\xi$
choices) or two center colors in the same block. For fixed $d$, the
first case gives $O_k(\xi\ell^{d-1})$ possible sets $D$, and the
second gives $O_k(\ell^{d-1})$ (it is absent for $d=1$).
Thus the additional covering cost is $O_k((1+\xi)\ell^{\ell-1})$,
which proves~\eqref{eq:nearcomplete}.

For the lower bound, replace the block-transversal indicators of the
colors in $U\cap\bigcup_i A_i$ by independent Bernoulli variables
of mean $1/\ell$. Within a block, the two laws differ in total variation
by $O_k(\ell^{-2})$: this follows by comparing the probabilities of
zero, one and at least two selected colors. Independence across blocks
then gives total variation $O_k(\ell^{-1})$ for the joint laws.
In the independent model, let $E_i$ be the event of selecting a color
in $A_i\cap U$ and write $u_i=|A_i\cap U|$ and $a=1-1/\ell$. Then
$\Pr(E_i)=1-a^{u_i}=p+O((1+\xi)/\ell)$. Harris's inequality~\cite{Harris,AS} gives $P_\ell\ge p^k-O_k((1+\xi)/\ell)$.

For $k\ge2$, take a pair $i,i'$ attaining $\omega$. The exact excess
above the product of the marginals is
\[
 \Pr(E_i\cap E_{i'})-\Pr(E_i)\Pr(E_{i'})
 =a^{u_i+u_{i'}}(a^{-\omega}-1)
 \ge a^{2\ell}(e^{\omega/\ell}-1).
\]
Applying Harris's inequality to the intersection of these two events
and the remaining events, and using $a^{2\ell}=e^{-2}+O(\ell^{-1})$,
yields the stated quantitative lower bound after the total variation
error is included. In particular, convergence to $p^k$ when $\xi=o(\ell)$
requires $\omega=o(\ell)$. Conversely, if every pairwise overlap is
$o(\ell)$, inclusion--exclusion (or the first two Bonferroni bounds)
gives $d_I=|I|\ell-o(\ell)$ for every nonempty $I$, so~\eqref{eq:nearcomplete}
gives convergence to $p^k$. For $k=1$ the same conclusion follows directly
from~\eqref{eq:nearcomplete}.
\end{proof}

\begin{example}\label{ex:coincident}
For $0\le\theta\le1$ and $k=2$, take the family $\F_c$ of Section~\ref{sec:two} with
$|A\cap D|=c=\lfloor\theta\ell\rfloor$. Then $d_{\{1\}}=d_{\{2\}}=\ell$ and $d_{\{1,2\}}=2\ell-c$, and
Theorem~\ref{thm:stability} gives $\cov_\ell(\F_c)/\ell^\ell\to1-2e^{-1}+e^{-2+\theta}$, in
agreement with Theorem~\ref{thm:two}. The limit increases from $p^2$ at $\theta=0$ to $p$ at
$\theta=1$.
\end{example}

\subsection{Existence of the normalized limit}\label{subsec:limit}

The preceding asymptotics concern prescribed block families. We now identify
the unrestricted limit with the extremal weight $\Gamma_k$ defined in
Section~\ref{sec:intro}. Inclusion of the feasible classes gives
$\Gamma_{k+1}\le\Gamma_k$.

\begin{theorem}[Limit characterization]\label{thm:limit}
For every fixed $k\ge0$,
\[
 \lim_{\ell\to\infty}\frac{t_k(\ell)}{\ell^\ell}
 =\inf_{\ell\ge1}\frac{t_k(\ell)}{\ell^\ell}
 =\Gamma_k.
\]
\end{theorem}

\begin{proof}
By Theorem~\ref{thm:weighted} and~\eqref{eq:min},
$t_k(\ell)/\ell^\ell\ge\Gamma_k$ for every $\ell$.

Fix an $s$-uniform family $\cA=(A_1,\dots,A_r)$ with $\delta(\cA)\le k$.
For $\ell\ge\max\{s,r\}$, write $\ell=qs+d$, $0\le d<s$. Replace each
color by $q$ copies of the same support and adjoin $d$ private colors
to each list, obtaining an $\ell$-uniform family $\cA_\ell$.
Every hitting set of $\cA$ lifts to one of $\cA_\ell$ of the same size;
conversely, identifying copies with their original colors and sending
private additions to arbitrary original colors of their lists maps
hitting sets of $\cA_\ell$ to hitting sets of $\cA$ without increasing
cardinality. Hence $\tau(\cA_\ell)=\tau(\cA)$ and the deficits coincide.

Let $z_S$ and $z_S(\ell)$ denote the support multiplicities in $\cA$ and
$\cA_\ell$, respectively, for nonempty $S\subseteq[r]$. Then
\[
 z_S(\ell)=qz_S+d\,\mathbf{1}_{\{|S|=1\}},\qquad
 \lim_{\ell\to\infty}\frac{z_S(\ell)}\ell=\frac{z_S}s.
\]
A minimal hitting set has distinct supports forming an inclusion-minimal
cover of $[r]$; conversely, each such cover with positive multiplicities
yields a minimal hitting set upon choosing one color of each support. Thus, summing over
all minimal covers $\mathcal P$ by nonempty subsets of $[r]$,
\[
 W_\ell(\cA_\ell)=\sum_{\mathcal P}\prod_{S\in\mathcal P}\frac{z_S(\ell)}\ell,
 \qquad
 \lim_{\ell\to\infty}W_\ell(\cA_\ell)
 =\sum_{\mathcal P}\prod_{S\in\mathcal P}\frac{z_S}s=W_s(\cA),
\]
by continuity of the finite polynomial. With $b=\ell+k-r\ge k$,
Theorem~\ref{thm:isoext} applies to $\cA_\ell\oplus b$, giving
$t_k(\ell)/\ell^\ell\le W_\ell(\cA_\ell)$. Taking the limit superior
and then the infimum over $\cA$ gives
\[
 \Gamma_k\le\inf_{\ell\ge1}\frac{t_k(\ell)}{\ell^\ell}
 \le\liminf_{\ell\to\infty}\frac{t_k(\ell)}{\ell^\ell}
 \le\limsup_{\ell\to\infty}\frac{t_k(\ell)}{\ell^\ell}
 \le\Gamma_k.
\]
This proves both equalities.
\end{proof}

\begin{corollary}[Submultiplicativity]\label{cor:submult}
For $j,k\ge0$, $\Gamma_{j+k}\le\Gamma_j\Gamma_k$.
Moreover $\Gamma_0=1$, $\Gamma_1=p$ and
\[
2^{-k}\le\Gamma_k\le p^k\qquad(k\ge1).
\]
\end{corollary}

\begin{proof}
Let $\cA$ and $\cA'$ be families of $s$-sets and $s'$-sets with deficits at most $j$ and $k$.
Replacing every color of $\cA$ by $s'$ colors of the same support, and every color of $\cA'$
by $s$ such colors, gives two families of $ss'$-sets with unchanged deficits and weights, by
the formula for the weight in the proof of Theorem~\ref{thm:limit}. Take their color sets
disjoint; the union has deficit at most $j+k$ and, by Theorem~\ref{thm:weighted}, weight
$W_s(\cA)W_{s'}(\cA')$. Taking infima proves submultiplicativity. Theorem~\ref{thm:limit} and the formulas of Erd\H{o}s, Rubin and Taylor and of
Hoffman and Johnson for $t_0(\ell)$ and $t_1(\ell)$ give $\Gamma_0=1$ and $\Gamma_1=p$; iteration gives
$\Gamma_k\le p^k$, and Theorem~\ref{thm:lower} gives the lower bound.
\end{proof}

Submultiplicativity and Fekete's subadditivity lemma~\cite{Fekete} also yield
\[
 \lim_{k\to\infty}\Gamma_k^{1/k}=\inf_{k\ge1}\Gamma_k^{1/k}\in[1/2,p].
\]
Indeed $\log\Gamma_k$ is subadditive and $\Gamma_k\ge2^{-k}$.

By Theorem~\ref{thm:limit}, the identity $\Gamma_k=p^k$ is equivalent to
$W_s(\cA)\ge p^k$ for every finite uniform family with $\delta(\cA)\le k$.
At deficit two, the matching obstruction reduces this extremal problem
to a small collection of structural types.

\section{Structure at deficit two}\label{sec:structure}

Deficits add across intersection components, and their weights multiply by
Theorem~\ref{thm:weighted}. Isolated lists have deficit zero and weight one;
all other components have positive deficit by Lemma~\ref{lem:matching}.
For $r\ge1$ define
\[
\sigma(r)=1-\Bigl(\frac r{r+1}\Bigr)^{r+1}.
\]
The function $\sigma$ decreases to $p$, since $(1-1/t)^t$ increases for $t>1$.
Moreover,
$\sigma(r)\ge p+e^{-1}\bigl(1-e^{-1/(2r+2)}\bigr)\ge p+e^{-1}/(2r+3)$, by
$\log(1-t)\le-t-t^2/2$ and $1-e^{-s}\ge s/(1+s)$.

\begin{lemma}[Components of deficit one]\label{lem:deficitone}
Let $\cA$ be a connected family of $\ell$-sets with $\delta(\cA)=1$. Then $I(\cA)$ is a star
or a triangle. If it is a star with $r$ leaves, then $W_\ell(\cA)\ge\sigma(r)$; if it is a
triangle, then $W_\ell(\cA)\ge11/16$.
Equality in the star bound holds precisely when every center--leaf intersection
has size $\ell/(r+1)$; equality in the triangle bound holds precisely when all
three pairwise intersections have size $\ell/4$.
\end{lemma}

\begin{proof}
Every color belongs to at most two lists, since otherwise $\delta(\cA)\ge2$.
By Lemma~\ref{lem:matching}, $\nu(I(\cA))=1$. The only connected graphs
with matching number one are stars and triangles.

Let $I(\cA)$ be a star with center $K_0$ and leaves $K_1,\dots,K_r$, let
$s_i=|K_0\cap K_i|$ and $z=\sum_is_i/\ell\le1$. A minimal hitting set either picks one color in
each leaf and meets $K_0$ among them, or picks one color of each leaf outside $K_0$ together
with a color of $K_0$ in no leaf. Hence, using the inequality of the arithmetic and geometric
means,
\[
W_\ell(\cA)=1-\prod_i\Bigl(1-\frac{s_i}\ell\Bigr)+(1-z)\prod_i\Bigl(1-\frac{s_i}\ell\Bigr)
=1-z\prod_i\Bigl(1-\frac{s_i}\ell\Bigr)\ge1-z\Bigl(1-\frac zr\Bigr)^r.
\]
The function $z(1-z/r)^r$ has its unique maximum on $[0,1]$ at $z=r/(r+1)$.
Equality in both estimates holds exactly when $s_i=\ell/(r+1)$ for all $i$.

For a triangle let $X,Y,Z$ be the pairwise intersection sizes divided by $\ell$, and
$u=1-X-Y$, $v=1-X-Z$, $w=1-Y-Z$ the normalized numbers of private colors. A minimal
hitting set consists of two colors meeting all three lists or of three private colors.
Counting the $2$-color covers according to their pair supports gives
\[
W_\ell(\cA)=X+Y+Z-XY-XZ-YZ+uvw .
\]
Substituting $X=(1-u-v+w)/2$, $Y=(1-u+v-w)/2$, $Z=(1+u-v-w)/2$ gives the identity
\[
4\,W_\ell(\cA)=3+(w-u-v+2uv)^2-4u(1-u)\,v(1-v).
\]
Since $u(1-u),v(1-v)\le1/4$, equality in the lower bound $11/16$ requires
and is attained at $u=v=w=1/2$, or equivalently $X=Y=Z=1/4$.
\end{proof}

To compare disconnected families with the canonical construction, we need a
finite-size upper estimate for its covering number.

\begin{lemma}\label{lem:U2upper}
For $\ell\ge3$, $U_2(\ell)/\ell^\ell\le p^2+\varphi(\ell)/\ell$, where
\[
\varphi(\ell)=e^{-1}-2e^{-2}+e^{-2+2/\ell+4/\ell^2}+\frac{2}{3e(\ell-1)}+\frac{2}{e^2\ell}
\]
is decreasing in $\ell$.
\end{lemma}

\begin{proof}
Write $U_2(\ell)/\ell^\ell=1-2(1-\tfrac1\ell)^\ell+(1-\tfrac2\ell)^\ell+\tfrac1\ell(1-\tfrac2\ell)^{\ell-2}$.
From $\ell\log(1-\tfrac1\ell)=-\sum_{n\ge1}\ell^{1-n}/n\ge-1-\tfrac1{2\ell}-\tfrac1{3\ell(\ell-1)}$
and $e^t\ge1+t$ we get
$(1-\tfrac1\ell)^\ell\ge e^{-1}\bigl(1-\tfrac1{2\ell}-\tfrac1{3\ell(\ell-1)}\bigr)$. From
$\log(1-t)\le-t-t^2/2$ we get $(1-\tfrac2\ell)^\ell\le e^{-2-2/\ell}\le e^{-2}(1-\tfrac2\ell+\tfrac2{\ell^2})$
and $(1-\tfrac2\ell)^{\ell-2}\le e^{-2+2/\ell+4/\ell^2}$. Adding the three estimates gives the
claim; each term of $\varphi$ decreases in $\ell$.
\end{proof}

\begin{theorem}[Concentration of the deficit]\label{thm:connected}
For every $\ell\ge3$, every admissible family of $\ell+2$ lists of size $\ell$ attaining
$t_2(\ell)$ has exactly one nontrivial intersection component, and that component has
deficit two.
\end{theorem}

\begin{proof}
For $\ell=3,4$, the assertion follows from Theorem~\ref{thm:exact}.
For $\ell\ge5$, set $u(5)=1451$ and $u(\ell)=U_2(\ell)$ for $\ell\ge6$.
Theorems~\ref{thm:two} and~\ref{thm:complete} give $t_2(\ell)\le u(\ell)$.
If $\F$ is extremal, then
\[
 W_\ell(\F)\le t_2(\ell)/\ell^\ell\le u(\ell)/\ell^\ell.
\]
If its deficit is not concentrated in one component of deficit two, all
nontrivial components have deficit one and there are at most two of them.
Lemma~\ref{lem:deficitone} gives the following lower bounds:
\begin{enumerate}
\item[(a)] $1$, for no nontrivial component;
\item[(b)] $L_b=\min\{11/16,\sigma(\ell+1)\}$, for one such component;
\item[(c)] $L_c=(11/16)\min\{11/16,\sigma(\ell-2)\}$, for two such
components, at least one a triangle;
\item[(d)] $L_d=\min_{1\le i<\ell}\sigma(i)\sigma(\ell-i)$, for two stars.
\end{enumerate}
In (d) the two leaf counts sum to at most $\ell$, so monotonicity of $\sigma$
allows the minimum to be taken at sum $\ell$. For $5\le\ell\le9$, the exact
rational comparisons in Table~\ref{tab:concentration} exclude all four cases.

For $\ell\ge10$, write $x=e^{-1}$. Lemma~\ref{lem:U2upper} gives
$u(\ell)/\ell^\ell\le p^2+\varphi(10)/\ell$. We use the elementary bounds
\[
 \varphi(10)<\frac{13}{40},\qquad
 p(11/16-p)>\frac{13}{400},\qquad
 2px>\frac{169}{400}.
\]
The exponential series gives $367/1000<x<46/125$, by truncating at degree
$6$ and bounding the remaining tail by $1/[7!(1-1/8)]$. Similarly,
$e^{6/25}<159/125$ by bounding the tail from degree three by
$(6/25)^3/[6(1-6/100)]$. Substitution in
$\varphi(10)=x(1+2/27)+x^2(e^{6/25}-9/5)$ proves the first inequality;
the other two follow from the same bounds on $x$.
Thus $u(\ell)/\ell^\ell<(11/16)p<p$, excluding (a)--(c). In (d), the bound
on $\sigma$ and the harmonic--arithmetic mean inequality give
\[
 \sigma(i)\sigma(\ell-i)\ge p^2+px\left(\frac1{2i+3}
 +\frac1{2(\ell-i)+3}\right)\ge p^2+\frac{2px}{\ell+3}.
\]
Since $\varphi(\ell)(1+3/\ell)\le(13/10)\varphi(10)<169/400<2px$,
this also exceeds $u(\ell)/\ell^\ell$, a contradiction.
\end{proof}

\begin{table}[ht]
\centering\small
\caption{Exact finite comparisons in Theorem~\ref{thm:connected}:
$\lfloor10^3(L_i-u(\ell)/\ell^\ell)\rfloor$ for $i=b,c,d$.
All entries are positive; case (a) is immediate.}
\label{tab:concentration}
\begin{tabular}{@{}rrrr@{}}
\toprule
$\ell$ & (b) & (c) & (d)\\
\midrule
5 & 195 & 5 & 16\\
6 & 205 & 11 & 16\\
7 & 211 & 15 & 18\\
8 & 216 & 18 & 16\\
9 & 219 & 20 & 16\\
\bottomrule
\end{tabular}
\end{table}

The remaining intersection component is constrained by the matching obstruction.
We use the following consequence of the Tutte--Berge formula.

\begin{figure}[t]
\centering
\begin{tikzpicture}
\begin{scope}
\node[hv,label={[lab]above:$A$}] (x) at (0.2,1.25) {}; \node[hv,label={[lab]above:$D$}] (y) at (1.8,1.25) {};
\draw[dashed,black!40] (x)--(y);
\foreach \i in {0,...,4}{\coordinate (b\i) at (\i*0.5,0); \draw[cbl,line width=0.7pt] (x)--(b\i); \draw[crd,line width=0.7pt] (y)--(b\i);}
\foreach \i in {0,...,4}{\node[vb] at (b\i) {};}
\node[sub] at (1,-0.6) {type $\mathsf C$: two centers};
\end{scope}
\begin{scope}[xshift=4.5cm]
\node[hv,label={[lab]above:$A$}] (x) at (1,1.35) {};
\coordinate (t1) at (0.35,0.45); \coordinate (t2) at (1.35,0.45); \coordinate (t3) at (0.85,-0.15);
\draw[line width=0.7pt] (t1)--(t2)--(t3)--(t1);
\coordinate (o1) at (2.0,0.55); \coordinate (o2) at (2.35,0.0);
\foreach \t in {t1,t2,o1,o2}{\draw[cbl,line width=0.7pt] (x)--(\t);}
\foreach \t in {t1,t2,t3}{\node[vw,fill=black!30] at (\t) {};}
\foreach \t in {o1,o2}{\node[vb] at (\t) {};}
\node[sub] at (1.2,-0.6) {type $\mathsf T$: center and triangle};
\end{scope}
\begin{scope}[xshift=9.4cm]
\foreach \i/\a in {1/90,2/162,3/234,4/306,5/18}{\coordinate (p\i) at ($(0.8,0.6)+(\a:0.75)$);}
\foreach \i/\j in {1/2,1/3,1/4,1/5,2/3,2/4,2/5,3/4,3/5,4/5}{\draw[line width=0.7pt,black!60] (p\i)--(p\j);}
\foreach \i in {1,...,5}{\node[vb] at (p\i) {};}
\node[sub] at (0.8,-0.6) {type $\mathsf S$: at most $5$ lists};
\end{scope}
\end{tikzpicture}
\caption{The three types of Lemma~\ref{lem:nu2} for the nontrivial component at $k=2$, with
typical edge sets; hollow vertices meet all edges, or all but those of the gray triangle. Type
$\mathsf C$ is settled by Theorem~\ref{thm:classa}; types $\mathsf T$ and $\mathsf S$ lead to $\Omega_{\mathsf T}$ and $\Omega_{\mathsf S}$
(Theorem~\ref{thm:finitevar}).}
\label{fig:classes}
\end{figure}
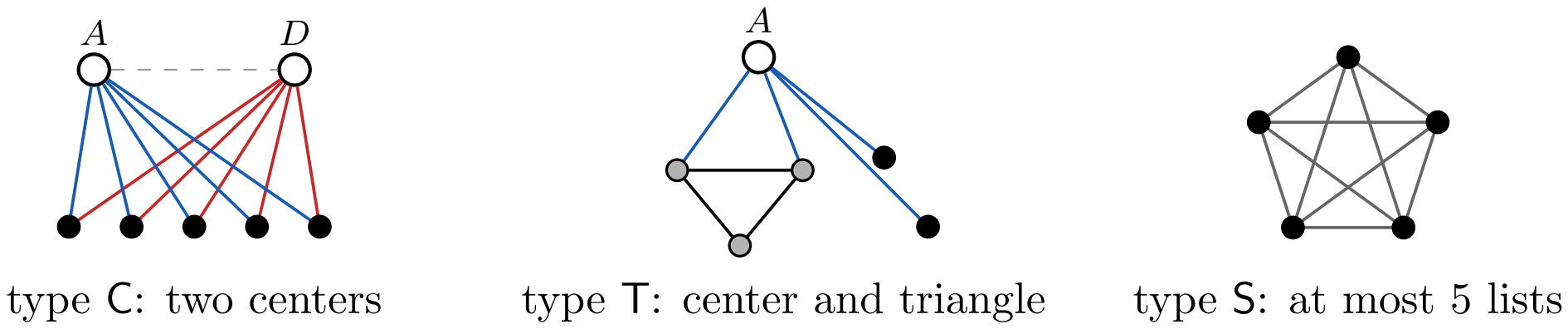

\begin{lemma}[Matching number at most two]\label{lem:nu2}
Every connected graph $G$ with $\nu(G)\le2$ satisfies at least one of the following
(Figure~\ref{fig:classes}):
\begin{enumerate}
\item[($\mathsf C$)] $G$ has a vertex cover of size at most two;
\item[($\mathsf T$)] $G$ has a vertex whose deletion leaves a triangle and isolated vertices;
\item[($\mathsf S$)] $G$ has at most $5$ vertices.
\end{enumerate}
We then say that $G$, and any family with intersection graph $G$, has \emph{type} $\mathsf C$,
$\mathsf T$ or $\mathsf S$, respectively; a graph may have more than one type.
\end{lemma}

\begin{proof}
The Tutte--Berge formula~\cite{LP} provides $S\subseteq V(G)$ with
$\nu(G)=|S|+\sum_Q\lfloor|Q|/2\rfloor$, the sum over the components $Q$ of $G-S$. If $|S|=2$, all
components of $G-S$ are single vertices, giving type $\mathsf C$. If $|S|=1$,
there is at most one nonsingleton component of $G-S$, on two or three vertices.
Unless it is a triangle, at most one additional vertex covers its edges, giving
type $\mathsf C$; otherwise $G$ has type $\mathsf T$. If $S=\varnothing$, then $G$ is a single
component with $\lfloor|V(G)|/2\rfloor\le2$, which is type $\mathsf S$.
\end{proof}

\begin{corollary}[Connected deficit-two families]\label{cor:gamma2}
Let $\Gamma_2^{\mathrm c}$ be the infimum of $W_s(\cA)$ over finite $s$-uniform
families whose intersection graphs are connected and whose deficit is two, with
$s\ge1$ unrestricted. Then
\[
\Gamma_2=\Gamma_2^{\mathrm c}\le p^2.
\]
In particular, $\Gamma_2=p^2$ if and only if every such family has weight at least
$p^2$. Each such family has type $\mathsf C$, $\mathsf T$ or $\mathsf S$ (Lemma~\ref{lem:nu2}).
\end{corollary}

\begin{proof}
The canonical family $\cB_2$ has intersection graph $K_{2,\ell}$ and deficit two
for $\ell\ge3$. By Theorems~\ref{thm:weighted} and~\ref{thm:secondgeneral},
\[
\Gamma_2^{\mathrm c}\le W_\ell(\cB_2)\le
\ell^{-\ell}\cov_\ell(\cB_2)=p^2+O(\ell^{-1}).
\]
Hence $\Gamma_2^{\mathrm c}\le p^2$. A family of deficit at most two either has
one component of deficit two and all remaining lists isolated, or has at most
two components of deficit one. In the first case its weight is at least
$\Gamma_2^{\mathrm c}$; in the second it is at least $p^2$ by
Lemma~\ref{lem:deficitone} and multiplicativity. Thus
$\Gamma_2\ge\Gamma_2^{\mathrm c}$, and the opposite inequality follows by inclusion
of the feasible classes. The structural assertion follows from Lemma~\ref{lem:matching}, which gives
$\nu\le2$, and Lemma~\ref{lem:nu2}.
\end{proof}

\begin{theorem}[Structural reduction]\label{thm:structure}
Let $\ell\ge3$ and let $\F$ be an extremal $\ell$-uniform family of $\ell+2$ lists.
Its unique nontrivial intersection component
$G$ has type $\mathsf C$, $\mathsf T$ or $\mathsf S$ (Lemma~\ref{lem:nu2}).
If it has type $\mathsf S$ and $\ell\ge5$, the family is $\K\oplus b$ with $b=\ell+2-|V(G)|\ge2$, and
$\cov_\ell(\F)=\ell^\ell W_\ell(\K)$ by Theorem~\ref{thm:isoext}.
\end{theorem}

\begin{proof}
Theorem~\ref{thm:connected} gives a unique nontrivial component of deficit two.
Apply Lemmas~\ref{lem:matching} and~\ref{lem:nu2} to it. In type $\mathsf S$,
$b=\ell+2-|V(G)|\ge2$ for $\ell\ge5$, so the identity~\eqref{eq:isoext} follows from
Theorem~\ref{thm:isoext}.
\end{proof}

The sharp weight inequality $W_s\ge p^2$ holds throughout type $\mathsf C$:
deleting a vertex cover of size two from the intersection graph leaves
pairwise disjoint lists. In fact no deficit hypothesis is needed.

\begin{theorem}[Two lists over a disjoint family]\label{thm:classa}
Let $s\ge1$, and let $\cA$ consist of pairwise disjoint $s$-sets $B_1,\dots,B_m$, with $m\ge0$,
and two further $s$-sets $A$ and $D$. Then $W_s(\cA)>p^2$. The infimum of the weights
over this class is $p^2$.
\end{theorem}

\begin{proof}
Put $U=\bigcup_iB_i$ and, for $i\in[m]$,
\[
\alpha_i=\tfrac1s|B_i\cap A\setminus D|,\quad \beta_i=\tfrac1s|B_i\cap D\setminus A|,\quad
\gamma_i=\tfrac1s|B_i\cap A\cap D|,\quad \rho_i=1-\alpha_i-\beta_i-\gamma_i,
\]
$x_i=\alpha_i+\gamma_i$ and $y_i=\beta_i+\gamma_i$. Let $\mu=\frac1s|(A\cap D)\setminus U|$,
$a=\sum_ix_i$ and $b=\sum_iy_i$, so that $|A\setminus U|=(1-a)s$ and $|D\setminus U|=(1-b)s$, and
put
\[
P_A=\prod_i(1-x_i),\qquad P_D=\prod_i(1-y_i),\qquad P_0=\prod_i\rho_i,\qquad
E=\sum_i\alpha_i\beta_i\prod_{j\ne i}\rho_j .
\]
The private-list criterion gives two kinds of minimal hitting sets.
A set with a multiply occupied block contains exactly two colors there,
one in $A\setminus D$ and one in $D\setminus A$, and one color outside
$A\cup D$ in each other block. Their total weight is $E$. All other
minimal hitting sets consist of a block transversal, augmented minimally
outside $U$ to meet both centers. The probabilities that a uniform
block transversal misses $A$, $D$, or both are $P_A$, $P_D$, and $P_0$.
Conditional on meeting both centers, the augmentation has weight one;
when only $A$ or only $D$ is missed it has weight $1-a$ or $1-b$,
respectively. When both are missed it has weight
$\mu+(1-a-\mu)(1-b-\mu)$. Averaging gives
\begin{equation}\label{eq:classa}
W_s(\cA)=1-aP_A-bP_D+c_0P_0+E,\qquad c_0=a+b-1+\mu+(1-a-\mu)(1-b-\mu).
\end{equation}
Sharpness follows from the canonical family $\F_0$: by Theorems~\ref{thm:weighted}
and~\ref{thm:secondgeneral}, $W_\ell(\F_0)\le p^2+O(\ell^{-1})$.

Put $u=a+b$ and write $(1-u)_+=\max\{1-u,0\}$. Completing the square in
$c_0=ab+\mu(u-1)+\mu^2$ gives $c_0\ge c:=ab-(1-u)_+^2/4$.
In particular, $c\le ab\le1$, and since $P_0\ge0$,
\begin{equation}\label{eq:classa1}
W_s(\cA)\ge1-aP_A-bP_D+cP_0+E .
\end{equation}
Suppose $c\le0$. Then $u\le1$ and $v:=ab\le(1-u)^2/4$.
Using $P_A\le e^{-a}\le(1+a)^{-1}$, the analogous bound for $P_D$,
and $P_0\le1$, we obtain
\begin{align*}
 1-W_s(\cA)&\le \frac{u+2v}{1+u+v}+\frac{(1-u)^2}{4}-v\\
 &\le\frac{u}{1+u}+\frac{(1-u)^2}{4}+\frac{1-u}{1+u}v\\
 &\le\frac{1+u^2}{2(1+u)}\le\frac12.
\end{align*}
The middle inequality in the first two lines follows from
$(u+2v)/(1+u+v)\le(u+2v)/(1+u)$; the next uses $v\le(1-u)^2/4$.
Thus $W_s(\cA)\ge1/2>p^2$.

It remains to treat $c>0$. Since $c\le1$ and $E\ge0$, \eqref{eq:classa1} implies
\[
W_s(\cA)\ge\widetilde W:=1-aP_A-bP_D+c\,(P_0+E).
\]
We bound this expression from below by two nonincreasing operations on the block data
$(\alpha_i,\beta_i,\gamma_i,\rho_i)$ of sum one in each block. Both preserve
$a,b$ and $c$; rationality is not required.

\emph{Overlap reduction.} Fix $i$ together with $x_i$ and $y_i$, and
write $P_0'$ and $E'$ for the quantities $P_0$ and $E$ computed without block $i$. Then
$P_0+E=\rho_i(P_0'+E')+\alpha_i\beta_iP_0'$ with $\rho_i=1-x_i-y_i+\gamma_i$ and
$\alpha_i\beta_i=(x_i-\gamma_i)(y_i-\gamma_i)$, so that
$\partial\widetilde W/\partial\gamma_i=c\,\bigl(E'+(\rho_i+\gamma_i)P_0'\bigr)\ge0$. Lowering every
$\gamma_i$ to $\max\{0,x_i+y_i-1\}$ therefore does not increase $\widetilde W$. Afterwards
$\gamma_i\rho_i=0$ for all $i$, and since $\sum_i(x_i+y_i)=u\le2$, at most one block, say
$B_{i_0}$, has $x_{i_0}+y_{i_0}>1$. The identity
$(1-x_i)(1-y_i)=\rho_i+\alpha_i\beta_i-\gamma_i\rho_i$ now gives, for any subfamily of blocks,
\begin{equation}\label{eq:classa2}
\prod(1-x_i)\prod(1-y_i)=\prod(\rho_i+\alpha_i\beta_i)\ \ge\ \prod\rho_i
+\sum\alpha_i\beta_i\prod_{j\ne i}\rho_j .
\end{equation}

\emph{Splitting.} For $\gamma_j=0$, replace block $j$ by two blocks with data
$(\alpha_j/2,\beta_j/2,0,1-(\alpha_j+\beta_j)/2)$, and write $P_A',P_D',P_0',E'$ for the quantities without block $j$.
Since $(1-t/2)^2=1-t+t^2/4$ and $E=\alpha_j\beta_jP_0'+\rho_jE'$, the change is
\[
4\,\Delta\widetilde W=-\bigl(aP_A'-c(P_0'+E')\bigr)\alpha_j^2-\bigl(bP_D'-c(P_0'+E')\bigr)\beta_j^2
+c\bigl(2E'-(\alpha_j+\beta_j)P_0'\bigr)\alpha_j\beta_j .
\]
Call block $j$ \emph{light} if $X+Y\le1$, where $X=aP_A'$ and $Y=bP_D'$. For a light block,
\eqref{eq:classa2} and $c\le ab$ give $c(P_0'+E')\le XY$ and $cE'\le XY$.
Consequently,
\[
 4\Delta\widetilde W\le -\bigl(X(1-Y)\alpha_j^2-2XY\alpha_j\beta_j
                 +Y(1-X)\beta_j^2\bigr)\le0.
\]
Indeed, the quadratic form has nonnegative diagonal entries and determinant
$XY(1-X-Y)\ge0$. It is positive definite if $X,Y>0$ and $X+Y<1$,
so the decrease is then strict for $\alpha_j+\beta_j>0$.

At most one block is not light, and it remains so under splitting other blocks.
Indeed, for distinct blocks $i,j$ and
$t=x_i+x_j\le a\le1$,
\[
a\prod_{h\ne i}(1-x_h)+a\prod_{h\ne j}(1-x_h)\le a(2-t)e^{-(a-t)}\le a(2-a)\le1,
\]
because $a(2-t)e^{-(a-t)}$ increases in $t\in[0,1]$. Adding the same bound for $b$
excludes two non-light blocks. If $B_{i_0}$ exists, every other block is light, as
$X+Y\le a(1-x_{i_0})+b(1-y_{i_0})\le2-x_{i_0}-y_{i_0}<1$. Splitting another block only increases the two products omitting $B_i$,
so a non-light block remains non-light.

\emph{Limiting configuration.} Freeze $B_{i_0}$ if it exists; otherwise
freeze the first non-light block, if one occurs. At each step split an unfrozen block of maximal
positive mass $x_j+y_j$; if none remains, stop. By the
observations above every split block is light, so $\widetilde W$ is nonincreasing. A split of a block of mass $x_j+y_j$ lowers the sum of squared masses
by $(x_j+y_j)^2/2$. Hence the maximal unfrozen mass tends to zero
(or is zero when the process stops). Write $(x_f,y_f)$ for the data of the frozen block, with
$(x_f,y_f)=(0,0)$, $\rho_f=1$ and $\alpha_f\beta_f=0$ if no block is frozen. Since their sums are fixed after freezing and their maximal mass tends to zero,
the products over unfrozen blocks tend to $e^{-(a-x_f)}$, $e^{-(b-y_f)}$ and $e^{-(u-x_f-y_f)}$,
the part of $E$ coming from unfrozen blocks is bounded by $b$ times the largest $\alpha_j$ among the unfrozen blocks, which tends to $0$, and
$\rho_f+\alpha_f\beta_f=(1-x_f)(1-y_f)$. Therefore
\[
\widetilde W\ge\Phi(P_A^*,P_D^*),\qquad \Phi(p_1,p_2)=1-ap_1-bp_2+c\,p_1p_2,
\]
where $P_A^*=(1-x_f)e^{-(a-x_f)}$ and $P_D^*=(1-y_f)e^{-(b-y_f)}$.

To evaluate this bound, note that on $[0,1]^2$ we have
$\partial\Phi/\partial p_1=-a+cp_2\le a(bp_2-1)\le0$ and likewise $\partial\Phi/\partial p_2\le0$,
while $(1-t)e^{-(a-t)}$ decreases in $t\in[0,a]$. Thus $P_A^*\le e^{-a}$, $P_D^*\le e^{-b}$ and
\begin{equation}\label{eq:classa4}
W_s(\cA)\ge\Phi(e^{-a},e^{-b})=(1-ae^{-a})(1-be^{-b})-(ab-c)e^{-u}.
\end{equation}
If $u<1$, then $c>0$ forces $(1-u)^2/4<ab\le u^2/4$, whence $u>1/2$. Put
$g(t)=e^{-1}-te^{-t}=\int_t^1(1-\lambda)e^{-\lambda}\,d\lambda\ge e^{-1}(1-t)^2/2$ for $t\in[0,1]$. Then
\[
(1-ae^{-a})(1-be^{-b})\ge p^2+p\bigl(g(a)+g(b)\bigr)\ge p^2+\frac{pe^{-1}}4(2-u)^2,
\]
and since $(1-u)/(2-u)<1/3$ and $pe^{-1}>1/9$ (as $2<e<3$), we get
$pe^{-1}(2-u)^2>(1-u)^2e^{-u}=4(ab-c)e^{-u}$, so~\eqref{eq:classa4} gives $W_s(\cA)>p^2$. If $u\ge1$,
then $c=ab$ and~\eqref{eq:classa4} reads $W_s(\cA)\ge(1-ae^{-a})(1-be^{-b})\ge p^2$, because
$te^{-t}\le e^{-1}$ on $[0,1]$ with equality only at $t=1$; the inequality is strict unless
$a=b=1$.

It remains to exclude equality at $a=b=1$. Then $c=1$, and $\Phi$ is
strictly decreasing in each coordinate on $[0,1)^2$. If the frozen block
has positive mass, $P_A^*<e^{-1}$ or $P_D^*<e^{-1}$, yielding strictness.
Otherwise the splitting process continues with total unfrozen mass two.
At a sufficiently late stage, all block masses are at most $\varepsilon$,
where $2e^{-1+\varepsilon}<1$ and $\varepsilon<1$. For a positive-mass
block selected at this stage, $0<X,Y\le e^{-1+\varepsilon}$, since all
factors in the products are positive. The strict splitting criterion above
applies. Thus the original weight strictly exceeds its limiting lower
bound $p^2$.
\end{proof}

\begin{corollary}\label{cor:classa}
\begin{enumerate}
\item[(i)] $\Gamma_2=p^2$ if and only if $W_s(\cA)\ge p^2$ for every connected uniform family
$\cA$ of deficit two that has type $\mathsf T$ or $\mathsf S$ but not type $\mathsf C$.
\item[(ii)] If $\ell\ge3$, $\F$ attains $t_2(\ell)$ and its nontrivial intersection component has type $\mathsf C$,
then $t_2(\ell)>p^2\ell^\ell$.
\end{enumerate}
\end{corollary}

\begin{proof}
Part (i) follows from Corollary~\ref{cor:gamma2} and Theorem~\ref{thm:classa}. For (ii), the
isolated lists of $\F$ and the lists of its component other than the two meeting all edges are
pairwise disjoint, so Theorem~\ref{thm:classa} applies to $\F$ itself, and
Theorem~\ref{thm:weighted} gives $t_2(\ell)=\cov_\ell(\F)\ge\ell^\ell W_\ell(\F)> p^2\ell^\ell$.
\end{proof}

It remains to control types $\mathsf T$ and $\mathsf S$. The first admits a
reduction to a triangle with one shortened list, while the second already
has bounded order.

\subsection{A finite-dimensional reduction at deficit two}\label{subsec:finitevar}

We extend the support-polynomial representation from the proof of
Theorem~\ref{thm:limit} to subfamilies. Let $\mathcal S$ be a collection of
nonempty subsets of $[r]$. For $J\subseteq[r]$, let $\mathfrak M_J$ consist
of the inclusion-minimal subcollections whose union contains $J$, and set
\begin{equation}\label{eq:supportpoly}
 \Psi_J(\boldsymbol x)=\sum_{\mathcal P\in\mathfrak M_J}\prod_{S\in\mathcal P}x_S,
 \qquad \boldsymbol x=(x_S)_{S\in\mathcal S}\ge0.
\end{equation}
If $x_S$ is the multiplicity of support $S$ divided by $s$, the private-list
criterion identifies $\Psi_J$ with the weight of the subfamily indexed by $J$:
one color is chosen for each support in a minimal cover of $J$. Supports are
indexed in the full family, even when restricting them to $J$.

\begin{lemma}[Adjoining one list]\label{lem:adjoin}
Let $\cA$ be a finite indexed family of $s$-sets and let $D$ be a set of $ts$ colors,
$0\le t\le1$. If $\cA^+$ is obtained by adjoining $D$ as a new indexed list, then
\[
 W_s(\cA^+)\le W_s(\cA),\qquad
 W_s(\cA^+)\ge\frac{t}{1+t-1/s}W_s(\cA)\quad(t>0).
\]
\end{lemma}

\begin{proof}
Put $W=W_s(\cA)$, $V=W_s(\cA^+)$, and let $H$ be the weight of the members of
$\cH(\cA)$ meeting $D$. The old minimal hitting sets meeting $D$ remain minimal. Any other minimal
hitting set of $\cA^+$ has a unique color $c$ with $D$ as its only private list:
otherwise it would already be minimal for $\cA$. Removing $c$ leaves a
minimal hitting set $Q$ of $\cA$ avoiding $D$. The new minimal sets are therefore obtained by testing minimality in $\cA^+$ of the uniquely represented sets $Q\cup\{c\}$ with
$Q\in\cH(\cA)$, $Q\cap D=\varnothing$, and $c\in D$.
Thus, if $L$ denotes the weight of the nonminimal extensions,
\[
 V=H+t(W-H)-L\le W.
\]
For each nonminimal extension $Q\cup\{c\}$ choose a minimal hitting set
$T\subsetneq Q\cup\{c\}$ of $\cA^+$. Then $T\cap D=\{c\}$ and $T\in\cH(\cA)$:
a proper hitting subset of $T$ for $\cA$ either contains $c$, contradicting minimality
for $\cA^+$, or lies in $T\setminus\{c\}\subsetneq Q$, contradicting minimality of $Q$.
For fixed $T$, the color $c$ is determined. By~\eqref{eq:extension}, the weight
charged to $T$ is at most
\[
 \frac1s\sum_{\substack{Q\in\cH(\cA),\ Q\cap D=\varnothing\\
 T\setminus\{c\}\subseteq Q}}s^{-|Q|}
 \le \frac1s\bigl(s^{1-|T|}-s^{-|T|}\bigr).
\]
Summing over $T$ gives $L\le(1-1/s)H$. Since $V\ge H$, for $t>0$ we have
$t\ge1/s$ and therefore
\[
 V\ge tW-(t-1/s)H\ge tW-(t-1/s)V.
\]
This is the asserted lower bound.
\end{proof}

\begin{proposition}[Adjunction to disjoint lists]\label{prop:disjointadjoin}
Let $B_1,\ldots,B_m$ be pairwise disjoint $s$-sets and $|D|=d=ts\le s$.
The minimum weight of $(B_1,\ldots,B_m,D)$ over all such families is
\begin{equation}\label{eq:disjointadjoin}
 1-(1-f/s)^{m+1-r}(1-(f+1)/s)^r,
 \qquad d=(m+1)f+r,\quad 0\le r<m+1,
\end{equation}
with factors of exponent zero omitted. For $t>0$ this is at least
$1-(1-t/(m+1))^{m+1}>1-e^{-t}$, and the latter bound is sharp as an infimum over
$m,s$ for fixed rational $t$.
\end{proposition}

\begin{proof}
Put $d_i=|D\cap B_i|$ for $i\in[m]$ and $d_0=|D\setminus\bigcup_iB_i|$.
The minimal hitting sets are the block transversals meeting $D$ and the block
transversals avoiding $D$ extended by one outside color of $D$. Their total weight is
$1-\prod_{i=0}^m(1-d_i/s)$. Since $\sum_i d_i=d$, transferring one unit from $d_i$ to $d_j$ when
$d_i\ge d_j+2$ does not decrease the product: the product of their two
factors increases by $(d_i-d_j-1)/s^2$. The sum of squared entries decreases,
so iteration terminates at a balanced vector. Such a vector is realizable
and maximizes the product, giving~\eqref{eq:disjointadjoin}.
The arithmetic--geometric mean inequality gives the asserted lower bound.
For fixed rational $t>0$, choose $s$ so that $ts/(m+1)$ is integral and let
$m\to\infty$; the balanced weights tend to $1-e^{-t}$.
\end{proof}

These estimates will control the effect of the shortened center in the
remaining unbounded-order type. For type $\mathsf T$, index the triangle
by $[3]$ and the partial center by $4$. Set
\begin{align*}
 \mathcal S_{\mathsf T}&=\{\varnothing\ne S\subseteq[4]:|S\cap[3]|\le2\},\\
 \mathcal P_{\mathsf T}&=\{\boldsymbol x\ge0:\ \sum_{S\ni i}x_S=1\ (i\in[3]),\quad
                                  \sum_{S\ni4}x_S\le1\},\\
 z&=1-\sum_{S\ni4}x_S,\qquad w=\Psi_{[3]}(\boldsymbol x),\quad v=\Psi_{[4]}(\boldsymbol x),
\end{align*}
where the coordinates range over $\mathcal S_{\mathsf T}$. Define
\begin{equation}\label{eq:omegab}
 \Omega_{\mathsf T}=\min_{\boldsymbol x\in\mathcal P_{\mathsf T}}
 \{w+(v-w)e^{-z}\}.
\end{equation}
For $1\le r\le5$, let $\mathcal S_r=\{S\subseteq[r]:1\le|S|\le3\}$ and let
$\mathcal P_r$ be the set of nonnegative vectors on $\mathcal S_r$ with unit row sums
for which every cover of $[r]$ by positive supports has at least $r-2$
members. Put
\[
 \Omega_{\mathsf S}=\min_{1\le r\le5}\ \min_{\boldsymbol x\in\mathcal P_r}
 \Psi_{[r]}(\boldsymbol x).
\]
Both domains are compact: $\mathcal P_{\mathsf T}$ is a rational polytope and
$\mathcal P_r$ a finite union of coordinate faces of the rational row-sum
polytope, since each forbidden cover forces at least one of its coordinates
to vanish. Rational points are dense in these domains. Clearing denominators realizes
rational points of $\mathcal P_r$ by uniform families of deficit at most two,
and those of $\mathcal P_{\mathsf T}$ by three full lists and a possibly
shortened fourth list. In particular, Lemma~\ref{lem:adjoin} and continuity give $v\le w$ on
$\mathcal P_{\mathsf T}$.

\begin{theorem}[Finite-dimensional characterization]\label{thm:finitevar}
One has
\[
 \Gamma_2=\min\{p^2,\Omega_{\mathsf T},\Omega_{\mathsf S}\}.
\]
The minimum defining $\Omega_{\mathsf T}$ is unchanged by imposing $x_{\{4\}}=0$, and
$\Omega_{\mathsf S}=\min_{\boldsymbol x\in\mathcal P_5}\Psi_{[5]}(\boldsymbol x)$.
Eliminating the singleton variables prescribed by the row sums leaves at most
$9$ and $20$ free coordinates, respectively. In particular,
$\Gamma_2=p^2$ if and only if $\Omega_{\mathsf T},\Omega_{\mathsf S}\ge p^2$.
\end{theorem}

\begin{proof}
By Corollary~\ref{cor:gamma2}, it suffices for the lower bound to consider connected
uniform families of deficit two. Type $\mathsf C$ has weight at least $p^2$ by
Theorem~\ref{thm:classa}. For type $\mathsf S$, there are at most $5$ lists and
no support has size greater than three, since a color in four lists would give
at least three units of deficit. The normalized support vector therefore lies in
$\mathcal P_r$ for some $r\le5$.

Consider type $\mathsf T$ outside type $\mathsf S$. Deleting the center $A$ leaves
three triangle lists and $m$ pairwise disjoint leaves $B_i$, disjoint also from the
triangle lists. Since the component is connected and has more than $5$ vertices,
some leaf meets $A$.
The three triangle lists cannot have a common color: together with a color
in $A\cap B_i$, it would cover $5$ lists with $2$ colors. Thus the triangle
and $A'=A\setminus\bigcup_iB_i$ define a point of $\mathcal P_{\mathsf T}$.
Put $z_i=|A\cap B_i|/s$, so $z=\sum_i z_i$. Every minimal hitting set contains
exactly one color of each leaf: two would both require $A$ as a private list. Its remaining colors form a minimal hitting set of the
triangle if the leaf transversal meets $A$, and of the triangle with $A'$ otherwise.
Conversely, each such combination is minimal. Consequently,
\begin{equation}\label{eq:triangleleaf}
 W_s(\cA)=w+(v-w)\prod_{i=1}^m(1-z_i)\ge w+(v-w)e^{-z},
\end{equation}
using $v\le w$ and $\prod_i(1-z_i)\le e^{-z}$. This proves the lower bound.

For the reverse inequality, Theorem~\ref{thm:limit} and the rational realizations
above give $\Gamma_2\le\Omega_{\mathsf S}$, while $\Gamma_2\le p^2$ is known.
Given a rational point of $\mathcal P_{\mathsf T}$ and $m\ge1$, clear denominators
with $s$ also chosen so that $sz/m$ is integral. Complete the center by
$sz$ new colors, partition them into $m$ groups of size $sz/m$, and extend
each group to an $s$-set by distinct new private colors. At least $m+2$ colors are needed to hit the leaves
and the triangle, so the resulting family of $m+4$ lists has deficit at most two.
The identity in~\eqref{eq:triangleleaf} applies also to these possibly disconnected
realizations and gives weight $w+(v-w)(1-z/m)^m$. Letting $m\to\infty$ and using
density and continuity proves $\Gamma_2\le\Omega_{\mathsf T}$.

To reduce the dimensions, first fix all coordinates except $y=x_{\{4\}}$ and write
$t=\sum_{S\ni4,\,S\ne\{4\}}x_S$. Then $0\le y\le1-t$ and $z=1-t-y$.
The triangle weight $w$ is independent of $y$. Let $L_0$ be the weight of triangle minimal hitting sets avoiding the
partial center at $y=0$, and put $v_0=v|_{y=0}$. The private-list criterion
gives $v=v_0+yL_0$ and $v_0\ge w-L_0$.
These identities and inequalities extend from rational to real support data by continuity.
The derivative of the objective with respect to $y$ is
\[
 e^{t+y-1}\bigl(v_0-w+(1+y)L_0\bigr)\ge0.
\]
Thus $y=0$ suffices; among the $12$ remaining coordinates, the $3$ triangle
singleton variables are fixed by the row sums.
For the second reduction, extend a point of $\mathcal P_r$ by $5-r$ isolated
singleton supports of mass one. Both deficit and weight are preserved, so it
suffices to minimize on $\mathcal P_5$. Its $5$ row sums determine the singleton
coordinates, leaving the $20$ pair and triple coordinates.
\end{proof}

\begin{corollary}\label{cor:gamma2lower}
The two minima and the limiting constant satisfy
\[
 \Omega_{\mathsf T}\ge\frac{11}{32},\qquad
 \Omega_{\mathsf S}\ge\frac14+\frac1{1960},\qquad
 \frac14+\frac1{1960}\le\Gamma_2\le p^2.
\]
\end{corollary}

\begin{proof}
Let $\boldsymbol x\in\mathcal P_{\mathsf T}$ be rational. The three triangle lists
have no common color, so their deficit is at most one. Each component of their intersection graph is an
isolated vertex, a star with at most two leaves or a triangle, so
Lemma~\ref{lem:deficitone} and multiplicativity give $w\ge11/16$, since
$\sigma(1),\sigma(2)>11/16$.
Lemma~\ref{lem:adjoin} with $t=1-z$ gives $v\ge(1-z)w/(2-z)$, which holds trivially
when $z=1$. Hence
\[
 w+(v-w)e^{-z}\ge w\Bigl(1-\frac{e^{-z}}{2-z}\Bigr)\ge\frac w2\ge\frac{11}{32},
\]
because $e^{-z}/(2-z)$ is nonincreasing on $[0,1]$. Density and continuity give
$\Omega_{\mathsf T}\ge11/32$.

By Theorem~\ref{thm:finitevar}, it suffices for the second bound to consider
$\boldsymbol x\in\mathcal P_5$. We first show that its positive supports admit
at most $49$ minimal covers of size three. Let $E$ be the graph on $[5]$ whose
edges are the complements of the positive triple supports. Admissibility
implies that the edges of $E$ pairwise intersect and that no edge of $E$ is
a positive pair support. Thus $E$ is empty, a star, or a triangle. Enlarge the
support set to all singletons, all pairs not in $E$, and the complements of edges
of $E$. No two of these supports cover $[5]$, so every $3$-support cover is minimal.

Write $b=|E|$ and $d_i=\deg_E(i)$. Inclusion--exclusion on the uncovered indices
counts the $3$-support covers of the enlarged system as
\[
 \binom{15}{3}-\sum_{i=1}^5\binom{10-b+2d_i}{3}
 +\sum_{1\le i<j\le5}\binom{6-b+d_i+d_j}{3}-(10-b).
\]
Indeed, the numbers of available supports contained in $[5]$, $[5]\setminus\{i\}$,
$[5]\setminus\{i,j\}$ are respectively $15$, $10-b+2d_i$, and $6-b+d_i+d_j$;
a $2$-element subset contains three supports precisely when it is not an edge
of $E$, and smaller subsets contribute zero. For the empty graph, the four
nonempty stars (with $1$ to $4$ edges), and the triangle, the formula
gives respectively $45,49,49,42,25,49$. The bound $49$ is attained at the support
level by taking $E$ to be a single edge, assigning sufficiently small positive
masses to the nonsingleton supports, and filling the row sums by singleton masses.

Regard each positive support as a single color of weight $x_S$, and write
$W=\Psi_{[5]}(\boldsymbol x)\le1$ by~\eqref{eq:extension} and rational approximation.
Let $X$ be the weight of the $3$-support
minimal covers and $Y=W-X$. By Cauchy--Schwarz their squared weights sum to at least
$X^2/49$. Applying~\eqref{eq:randomorder} with $r=5$ and dropping the quadratic
terms for covers of size at least four gives
\[
 1\le4X+2Y-\frac{8X^2}{245}
 \le4W-\frac{8W^2}{245},
\]
where the last step uses $W^2-X^2=Y(W+X)\le2Y$. In fact the quadratic gives
$W\ge(2+\sqrt{4-8/245})^{-1}$. For the stated rational bound, use $W\ge1/4$
to obtain $4W\ge1+8W^2/245\ge1+1/490$. The final assertion follows from the variational identity,
$11/32>1/4+1/1960$, and $p^2>9/25$.
\end{proof}

\subsection{The threshold at \texorpdfstring{$\ell=5$}{ell=5}}\label{subsec:t25}

The structural types also yield an exact finite computation: at $\ell=5$,
Theorem~\ref{thm:structure} reduces the $7$-list search to three restricted
incidence enumerations.

\begin{theorem}\label{thm:t25}
One has $t_2(5)=1451$; equivalently, $\ch(K_{7,n})\ge6$ if and only if $n\ge1451$.
The unique extremal family on the $7$-vertex part, up to isomorphism, is
$\K_{K_5^\circ}\oplus2$.
\end{theorem}

\begin{proof}
The upper bound is Theorem~\ref{thm:complete}(iii). By
Theorem~\ref{thm:structure}, an extremal family has a unique nontrivial
component of type $\mathsf C$, $\mathsf T$ or $\mathsf S$.
The following three searches use exact integer arithmetic and are implemented
in \nolinkurl{verify_t2_5.py} of the archive~\cite{data}.

Consider first type $\mathsf C$. Deleting the centers $A,D$ leaves $5$ disjoint lists $B_i$. Modulo block permutations,
the incidence data consist of a multiset of integer triples
$(u_i,v_i,g_i)=(|A\cap B_i|,|D\cap B_i|,|A\cap D\cap B_i|)$ satisfying
\[
 0\le u_i,v_i\le5,\qquad 0\le g_i\le\min(u_i,v_i),\qquad u_i+v_i-g_i\le5.
\]
Put $a_*=\sum_i u_i$ and $b_*=\sum_i v_i$; exchanging the centers gives
$a_*\le b_*\le5$. The common multiplicity $j_*$ outside the blocks satisfies
$0\le j_*\le\min(5-a_*,5-b_*)$; the two outside private multiplicities are
$5-a_*-j_*$ and $5-b_*-j_*$. These conditions suffice for realization.

Put $\varrho_i=5-u_i-v_i+g_i$ and
\begin{align*}
 \Pi_A&=\prod_i(5-u_i),\qquad \Pi_D=\prod_i(5-v_i),\qquad \Pi_0=\prod_i \varrho_i,\\
 E_*&=\sum_i(u_i-g_i)(v_i-g_i)\prod_{h\ne i}\varrho_h,\\
 C_*&=5(a_*+b_*-5+j_*)+(5-a_*-j_*)(5-b_*-j_*).
\end{align*}
Scaling~\eqref{eq:classa} gives
\[
 5^7W_5=5^7-5a_*\Pi_A-5b_*\Pi_D+C_*\Pi_0+5E_*.
\]
Enumerate the triples in nondecreasing lexicographic order, subject to the two
residual center capacities, and then enumerate $j_*$. This gives $3209$
configurations (not necessarily distinct up to isomorphism), of which exactly $6$
satisfy $5^7W_5\le25\cdot1451$; all others are excluded by~\eqref{eq:weighted}.

For the $6$ remaining configurations, enumerate the distinct images of the
$5^7$ choice functions and retain those satisfying the private-list criterion.
This gives precisely $\cH(\F)$. Apply the integer certificate inequality of
Section~\ref{subsec:certificates} to $\mathcal R=\{T\in\cH(\F):|T|>5\}$:
with nonnegative integer weights $y_T$, capacity $\Lambda_*$, and total weight
$Y_*=\sum_{T\in\mathcal R}y_T$, the verified lower bound is
$h_5+\lceil Y_*/\Lambda_*\rceil>1451$ (Table~\ref{tab:t25C}). The stored weights are indexed by signatures: for each distinct
block triple, sort lexicographically the $4$-tuples of hitting-set counts
(common, $A$-only, $D$-only, neither) across blocks of that triple; concatenate
the groups in triple order and append the outside counts (common, $A$-only, $D$-only). The verifier checks the capacity on every $5$-subset of
members of $\mathcal R$; all other $5$-sets have load zero. No optimization solver is required.

\begin{table}[ht]
\centering\small
\caption{Type-$\mathsf C$ configurations not excluded by the weighted bound.
Write $ij$ for $(i,j,0)$ and use exponents for multiplicities; all have $j_*=0$.}
\label{tab:t25C}
\begin{tabular}{@{}lrrrrrr@{}}
\toprule
Block multiset & $h_5$ & $h_6$ & $h_7$ & $\Lambda_*$ & $Y_*$ & lower bound\\
\midrule
$00,11^4$       &970&2290&405&15&7275&1455\\
$01,10,11^3$    &997&2128&432&16&7760&1482\\
$01,11^4$       &1145&1388&0&12&3720&1455\\
$01,11^3,21$    &1357&432&0&4&432&1465\\
$10,11^3,12$    &1357&432&0&4&432&1465\\
$11^5$          &1320&405&0&3&405&1455\\
\bottomrule
\end{tabular}
\end{table}

Next let the component have type $\mathsf T$ but not type $\mathsf S$.
Deleting the center leaves the triangle and three disjoint lists, the latter
also disjoint from the triangle. As in the proof of Theorem~\ref{thm:finitevar},
the triangle has only singleton and pair supports.
Order the pair multiplicities $n_{12}\ge n_{13}\ge n_{23}\ge1$ by permuting the
triangle lists. The singleton multiplicities $5-\sum_{j\ne i}n_{ij}$ must
be nonnegative, with $n_{ji}=n_{ij}$.
Split each of these $6$ multiplicities according to membership in the center.
If $t$ colors of the triangle lie in the center, choose its outside private
multiplicity $j\in[0,5-t]$, integral, and an unordered triple $(d_1,d_2,d_3)$
of nonnegative integers summing to $5-t-j$. This domain contains all admissible
configurations of the indicated type; it may also include disconnected or
inadmissible configurations, which cannot invalidate a lower bound.

For the $4$-list partial core put $w_*=5^3w$ and $v_*=5^4v$, where $w,v$ are
the support-polynomial evaluations of~\eqref{eq:supportpoly}. By~\eqref{eq:triangleleaf},
\[
 5^7W_5=5^4w_*+(v_*-5w_*)\prod_{i=1}^3(5-d_i).
\]
The minimum of this integer expression over the $3474$ configurations is $37287$.
Hence~\eqref{eq:weighted} gives $\cov_5(\F)\ge\lceil37287/25\rceil=1492>1451$.

It remains to treat type $\mathsf S$. Extend the nontrivial component to a $5$-list core $\K$ using isolated lists,
leaving two isolated blocks. Theorem~\ref{thm:isoext} gives
$\cov_5(\F)=5^5W_5(\K)$. Let $z_S$ be the multiplicity of support $S\subseteq[5]$.
The core is feasible exactly when $\tau(\K)\ge3$, or equivalently its
normalized support vector belongs to $\mathcal P_5$. Use the recursion of
Section~\ref{subsec:certificates} on the $20$ pair and triple multiplicities,
pruning whenever two positive supports cover $[5]$. Singleton multiplicities
are the residual capacities and cannot create such a cover. Every feasible
labelled vector is thus enumerated once. For each vector evaluate
\[
 5^5W_5(\K)=\sum_{\mathcal P}5^{5-|\mathcal P|}\prod_{S\in\mathcal P}z_S,
\]
where $\mathcal P$ runs over inclusion-minimal support covers of $[5]$ of sizes
$3$ through $5$. Among the $277791$ vectors, the minimum is $1451$, attained
only by $z_S=1$ for $1\le|S|\le2$ and $z_S=0$ for $|S|=3$.
This is the connected core $\K_{K_5^\circ}$, so the original family is
$\K_{K_5^\circ}\oplus2$. The preceding exclusions establish both the lower bound
and uniqueness.
\end{proof}

\begin{corollary}[Optimal completions at $t_2(5)$]\label{cor:t25completions}
The family $\K_{K_5^\circ}\oplus2$ has exactly $2^{65}$ optimal
completions on its fixed color set. Up to isomorphism, their number is
\begin{equation}\label{eq:t25orbits}
\begin{aligned}
 J=\frac1{240}\bigl(&2^{65}+10\cdot2^{42}+15\cdot2^{35}
 +20\cdot2^{25}\\
 &+30\cdot2^{18}+20\cdot2^{16}+24\cdot2^{13}\bigr)
 =153723052683169792.
\end{aligned}
\end{equation}
\end{corollary}

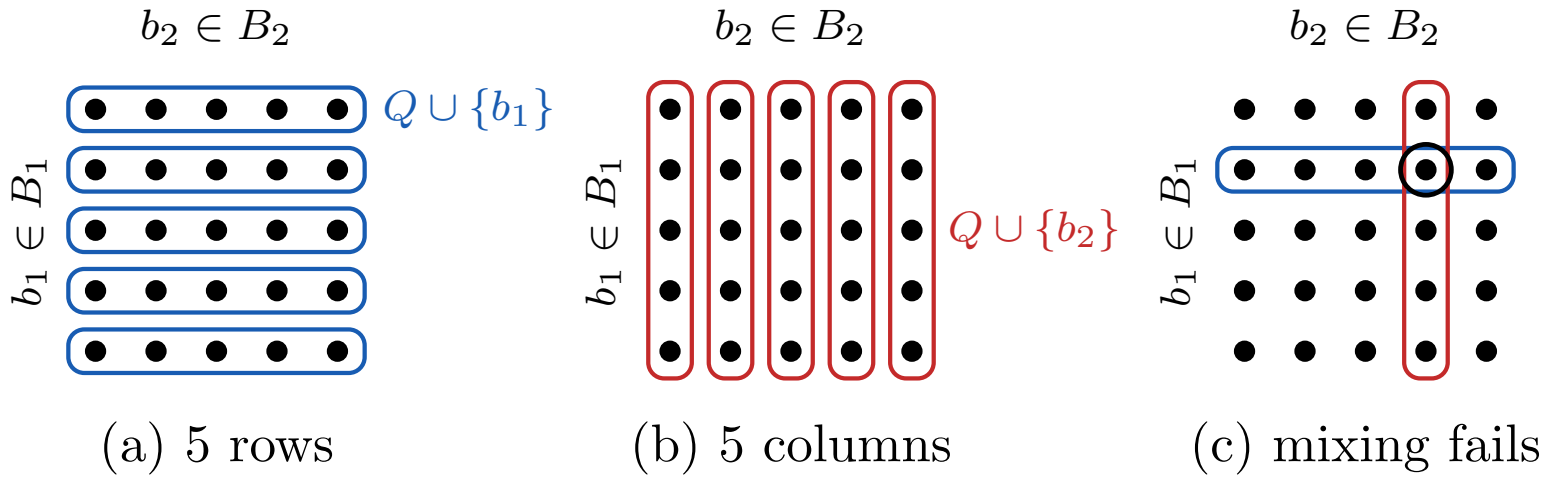
\begin{figure}[t]
\centering
\begin{tikzpicture}[scale=0.4]
\newcommand{\grid}{%
 \foreach \i in {1,...,5}{\foreach \j in {1,...,5}{\node[vb,minimum size=3.4pt] at (\j,-\i) {};}}
 \node[lab,rotate=90] at (-0.1,-3) {$b_1\in B_1$}; \node[lab] at (3,0.35) {$b_2\in B_2$};}
\begin{scope}
\grid
\foreach \k in {1,...,5}{\draw[rounded corners=3pt,draw=cbl,line width=0.8pt] (0.55,-\k-0.36) rectangle (5.45,-\k+0.36);}
\node[lab,text=cbl,anchor=west] at (5.6,-1) {$Q\cup\{b_1\}$};
\node[sub] at (3,-6.6) {(a) $5$ rows};
\end{scope}
\begin{scope}[xshift=9.5cm]
\grid
\foreach \k in {1,...,5}{\draw[rounded corners=3pt,draw=crd,line width=0.8pt] (\k-0.36,-5.45) rectangle (\k+0.36,-0.55);}
\node[lab,text=crd,anchor=west] at (5.45,-3) {$Q\cup\{b_2\}$};
\node[sub] at (3,-6.6) {(b) $5$ columns};
\end{scope}
\begin{scope}[xshift=19cm]
\grid
\draw[rounded corners=3pt,draw=cbl,line width=0.8pt] (0.55,-2-0.36) rectangle (5.45,-2+0.36);
\draw[rounded corners=3pt,draw=crd,line width=0.8pt] (4-0.36,-5.45) rectangle (4+0.36,-0.55);
\draw[line width=0.9pt] (4,-2) circle (0.42);
\node[sub] at (3,-6.6) {(c) mixing fails};
\end{scope}
\end{tikzpicture}
\caption{For a core cover $Q$ with $4$ colors, each point $(b_1,b_2)$ stands for
the minimal hitting set $Q\cup\{b_1,b_2\}$. A completion member $Q\cup\{b_1\}$
covers a row and $Q\cup\{b_2\}$ covers a column. (a), (b) The two exact covers.
(c) A row and a column share a point (circled), so an exact cover cannot use
both directions.}
\label{fig:rowscols}
\end{figure}

\begin{proof}
Write $\F=\K\oplus2$, where $\K=\K_{K_5^\circ}$, with isolated
blocks $B_1,B_2$, and let $\C$ be an optimal completion of $\F$.
Since $|\C|=5^5W_5(\F)$, the equality characterization following
Theorem~\ref{thm:weighted} implies that every minimal hitting set contains exactly one member
of $\C$ and that
\[
 \sum_{\substack{T\in\cH(\F)\\ C\subseteq T}}5^{5-|T|}=1
 \qquad(C\in\C).
\]
Fix $C\in\C$ and put $Q=C\cap\bigcup_{L\in\K}L$.
Since $C$ extends to a minimal hitting set, it contains at most
one color from each isolated block, and hence $|Q|\ge3$.
Moreover, every edge of $Q$ has a private vertex in $Q$.

If $Q$ misses a vertex $w$, its edges cover at most four vertices.
The private vertices of distinct edges are disjoint. As $|Q|\ge3$ and
at most four vertices are covered, some edge $e\in Q$ has exactly one
private vertex $v$.
Order the lists with $E_w$ first in the extension process of
Theorem~\ref{thm:weighted}, starting from $C$.
With probability $1/5$ the first selected color is $wv$, rendering
$e$ redundant in every subsequent hitting set. This contradicts
equality in~\eqref{eq:extension}, which is independent of the list
order. Thus $Q$ covers the core and, by minimality of any minimal
hitting set containing $C$, belongs to $\cH(\K)$.

All extensions of $3$-color core covers by one color from each block,
and the unique $5$-color core cover, are forced. For each $4$-color core cover $Q$, the remaining members
of $\C$ containing $Q$ correspond to rows or columns of
$B_1\times B_2$. They must partition this product. Since every
row meets every column, the partition consists of all rows or all
columns (Figure~\ref{fig:rowscols}). Conversely, these choices
are independent and yield optimal completions by
Theorem~\ref{thm:isoext}. As there are $65$ core covers with $4$ colors,
the number of completions is $2^{65}$.

Let $\mathcal Q$ denote the set of $4$-color core covers.
A completion is thus encoded by a map
$\phi:\mathcal Q\to\{1,2\}$ specifying the retained block for each
cover. An isomorphism of completions preserves the core, since the isolated
lists meet no other list, and it may exchange the two isolated blocks. Since every edge and loop of $K_5^\circ$ specifies a unique
color, the effective automorphism action on the maps is that of $\mathfrak S_5\times C_2$;
permutations within the isolated blocks act trivially, while $C_2$
exchanges the two blocks. If $c(\pi)$ denotes the number of cycles
induced by $\pi\in\mathfrak S_5$ on $\mathcal Q$, then $\pi$ fixes
$2^{c(\pi)}$ maps. Its composition with the block exchange fixes
none, since $|\mathcal Q|=65$ is odd and hence an induced cycle
has odd length. Burnside's lemma gives
\[
 J=\frac1{240}\sum_{\pi\in\mathfrak S_5}2^{c(\pi)}.
\]

By Lemma~\ref{lem:edgecover}, every member of $\mathcal Q$ consists
of one nontrivial star and loops at the remaining vertices. For
$\pi\in\mathfrak S_5$ with $f$ fixed vertices, $b$ transpositions
and $a$ cycles in total, the number of fixed covers is
\[
 F(\pi)=\binom f2+b+f(2^{a-1}-f).
\]
The first two terms count invariant pairs ($1$-edge stars).
A larger star has a fixed center and a leaf set formed by a union
of cycles other than the center's singleton cycle. Excluding the
empty set and the $f-1$ singleton leaf sets gives the last term.
If $d=\operatorname{ord}(\pi)$, Burnside's lemma applied to
$\langle\pi\rangle$ yields
$c(\pi)=d^{-1}\sum_{j=0}^{d-1}F(\pi^j)$, giving
\[
\begin{array}{c|rrrrrrr}
\text{Cycle type}&1^5&2\,1^3&2^2\,1&3\,1^2&3\,2&4\,1&5\\
\hline
\text{Class size}&1&10&15&20&20&30&24\\
c(\pi)&65&42&35&25&16&18&13
\end{array}
\]
Substitution into the orbit sum gives~\eqref{eq:t25orbits}.
\end{proof}

The distinction between extremal families and their completions persists
beyond this exact threshold, motivating the classification problem below.

\section{Conclusion and open problems}\label{sec:open}

Table~\ref{tab:values} summarizes the case $k=2$. The canonical construction is
suboptimal for $3\le\ell\le5$, whereas the restricted searches of
Remark~\ref{rem:Kl1} find no better core for $\ell=6,7$. This suggests the
following conjecture.

\begin{table}[ht]
\centering
\caption{Forced counts, canonical covering numbers and exact thresholds or upper
bounds at $k=2$. For $\ell=2$, use Remark~\ref{rem:ell2}.}
\label{tab:values}
\begin{tabular}{@{}rrrr@{}}
\toprule
$\ell$ & $N(\ell,2)$ & $\cov_\ell(\F_0)$ & $t_2(\ell)$\\
\midrule
2&2&2&$2$\\
3&12&15&$13$\\
4&110&126&$122$\\
5&1320&1455&$1451$\\
6&19502&21038&$\le21038$\\
7&341796&363671&$\le363671$\\
\bottomrule
\end{tabular}
\end{table}

\begin{conjecture}[Canonical optimality]\label{prob:U2}
For every $\ell\ge6$, $t_2(\ell)=U_2(\ell)$.
\end{conjecture}

By Theorem~\ref{thm:structure}, it suffices to consider types $\mathsf C$,
$\mathsf T$ and $\mathsf S$. The sharp weight bound for type $\mathsf C$
(Theorem~\ref{thm:classa}) does not establish finite canonical optimality.

By Theorems~\ref{thm:limit} and~\ref{thm:secondgeneral},
Conjecture~\ref{prob:U2} implies $\Gamma_2=p^2$. This motivates a weight
inequality for arbitrary deficit.

\begin{conjecture}[Extremal weight]\label{prob:const}
Every nonempty finite $s$-uniform indexed family $\cA$, $s\ge1$, satisfies
\[
 W_s(\cA)\ge p^{\delta(\cA)},
\]
where $\delta(\cA)=|\cA|-\tau(\cA)$ is its deficit.
\end{conjecture}

By Theorem~\ref{thm:limit} and Corollary~\ref{cor:submult}, this is equivalent
to $\Gamma_k=p^k$ for every $k\ge2$, the cases $k=0,1$ being settled by the formulas of
Erd\H{o}s, Rubin and Taylor and of Hoffman and Johnson.
By submultiplicativity, a counterexample at any deficit $k$ would propagate
to all its positive multiples: $\Gamma_{jk}\le\Gamma_k^j<p^{jk}$ for $j\ge1$.

At deficit two, the conjecture reduces to
$\min\{\Omega_{\mathsf T},\Omega_{\mathsf S}\}\ge p^2$
(Theorem~\ref{thm:finitevar}). Corollary~\ref{cor:gamma2lower} and explicit
feasible points give
\[
 \frac{11}{32}\le\Omega_{\mathsf T}\le\frac{11}{16}p,
 \qquad
 \frac14+\frac1{1960}\le\Omega_{\mathsf S}\le\frac{1451}{5^5}.
\]
The first upper bound uses the triangle with normalized singleton and pair
weights $1/2$ and $1/4$, respectively, and empty partial center
($z=1$, $w=11/16$, $v=0$). The second uses $\K_{K_5^\circ}$
(Theorem~\ref{thm:complete}(iii)).

The reduction for type $\mathsf T$ suggests a local inequality under the
adjunction of a list.

\begin{conjecture}[Sharp adjunction]\label{prob:adjoin}
Let $\cA$ be a finite indexed family of $s$-sets and let $D$ be a set of $d$
colors, where $0\le d\le s$ and $s\ge1$. If $\cA^+$ is obtained by adjoining
$D$ and $t=d/s$, then
\[
 W_s(\cA^+)\ge(1-e^{-t})W_s(\cA).
\]
\end{conjecture}

The proposed factor is sharp as an infimum for disjoint base lists
(Proposition~\ref{prop:disjointadjoin}), whereas Lemma~\ref{lem:adjoin} gives
the unconditional factor $t/(1+t-1/s)$ for $t>0$.
Conjecture~\ref{prob:adjoin} would imply $W_s(\cA)\ge p^h$ whenever
$I(\cA)$ has a vertex cover of size $h$, by successively restoring its lists
to the disjoint subfamily. For type $\mathsf T$, rational realization and
continuity would give $v\ge(1-e^{-(1-z)})w$ in~\eqref{eq:omegab}, so that
\[
 w+(v-w)e^{-z}\ge pw\ge\frac{11}{16}p.
\]
Together with the feasible point above, this would yield
$\Omega_{\mathsf T}=11p/16>p^2$, leaving only the $5$-list inequality
$\Omega_{\mathsf S}\ge p^2$ to establish Conjecture~\ref{prob:const} at deficit two.

Uniqueness of an extremal family need not imply uniqueness of its completion
(Corollary~\ref{cor:t25completions}; see also Proposition~\ref{prop:noniso}).

\begin{problem}[Extremal classification]\label{prob:rigid}
For each fixed $k\ge2$ and every $\ell\ge1$, classify, up to isomorphism,
the admissible families attaining $t_k(\ell)$ and their optimal completions.
\end{problem}

\paragraph{Data and code availability.}
The source code, integer dual certificates, and verification logs accompanying this article
are available at \url{https://github.com/aallagan/choice-number-thresholds} and archived
on Zenodo (version~1.0.0) at \url{https://doi.org/10.5281/zenodo.24640259}~\cite{data}.

\end{document}